\documentclass[a4paper]{amsart}
\usepackage[UKenglish]{babel}
\usepackage[T2A]{fontenc}

\usepackage{amsmath, amssymb, amscd, amsthm, amsfonts}
\usepackage{mathdots}
\usepackage{mathrsfs}       

\usepackage{float}
\usepackage{graphicx}

\usepackage{bbm} 
\usepackage{microtype} 
\usepackage[normalem]{ulem}  

\usepackage[unicode, pdftex]{hyperref}
\graphicspath{{pictures}}
\usepackage{hyperref}

\usepackage{graphicx}
\usepackage{accents}

\usepackage{bm}

\usepackage[usenames]{color}
\usepackage{colortbl}

\usepackage{colonequals} 
\usepackage{mathtools}

\usepackage[all]{xy}
\usepackage{caption}
\usepackage{subcaption}

\usepackage{tikz,tkz-euclide}
\usepackage{tikz-cd}
\usetikzlibrary{arrows}
\usetikzlibrary {patterns,patterns.meta}
\usepackage{tikz-3dplot}
\usetikzlibrary{shapes.geometric, calc} 

\usepackage{colonequals} 
\usepackage{blkarray, bigstrut} %
\usepackage{comment}

\def\le{\leqslant}
\def\ge{\geqslant}

\def\geq{\geqslant}

\newcommand{\longhookrightarrow}{\lhook\joinrel\longrightarrow}

\newcommand{\hr}[2][]{\hyperref[#2]{#1~\ref{#2}}}

\makeatletter
\newtheorem*{rep@theorem}{\rep@title}
\newcommand{\newreptheorem}[2]{%
\newenvironment{rep#1}[1]{%
 \def\rep@title{#2 \ref{##1}}%
 \begin{rep@theorem}}%
 {\end{rep@theorem}}}
\makeatother

\newreptheorem{theorem}{Theorem}

\newtheorem{theorem}{Theorem}[section]
\newtheorem{proposition}[theorem]{Proposition}
\newtheorem{lemma}[theorem]{Lemma}

\newtheorem{corollary}[theorem]{Corollary}
\newtheorem{assumption}[theorem]{Assumption}

\theoremstyle{definition}
\newtheorem{example}[theorem]{Example}

\newtheorem{remark}[theorem]{Remark}

\numberwithin{equation}{section}

\DeclareMathAlphabet{\mathbbmsl}{U}{bbm}{m}{sl}

\makeatletter
\@namedef{subjclassname@2020}{%
  \textup{2020} Mathematics Subject Classification}
\makeatother

\begin{document}

\title[Chow Quotient in Toric Topology]
{Chow Quotient in Toric Topology}

\author[Matvey A. Sergeev]{Matvey A. Sergeev}
\author[Semyon O. Malygin]{Semyon O. Malygin}

\address{National Research University Higher School of Economics, Russian Federation} \email{matveys.studios@gmail.com}

\address{Skoltech and National Research University Higher School of Economics, Russian Federation} \email{somalygin@edu.hse.ru}



\begin{abstract}
We construct the Buchstaber--Terzi\'c orbit space model for the action of the compact torus $T^n = (S^1)^n$ on a nonsingular projective variety $X\subseteq \mathbb{C}P^N$ that arises from an action of the algebraic torus $(\mathbb{C}^*)^n$ with weights in general position. We show that the Chow quotient $X/\!\!/_{Ch}(\mathbb{C}^*)^n$ can be taken as the universal space of parameters, describe the virtual spaces of parameters $\widetilde F_\sigma$ in terms of algebraic cycles, and describe the structural projections $\widetilde F_\sigma \to F_\sigma$ to the spaces of parameters $F_\sigma$ in terms of dominant morphisms from the Chow quotient to GIT quotients. In the second part of the paper, for a projective toric variety $X$ over the moment polytope $P$ with dense torus $(\mathbb{C}^*)^n$, concentrating on the actions of compact tori $T^k$ arising from the action of an algebraic subtorus $(\mathbb{C}^*)^k$ in general position in $(\mathbb{C}^*)^n$, we give a description of the structural data of the Buchstaber--Terzi\'c model for the orbit space $X/T^k$ in terms of the geometry and combinatorics of the moment polytope $Q$ for the $(\mathbb{C}^*)^k$-action and the fiber polytope $P_\pi$ for the projection $\pi \colon P \to Q$ induced by the embedding $(\mathbb{C}^*)^k\hookrightarrow (\mathbb{C}^*)^n$. In the case of the projective space $\mathbb{C}P^n$ with an effective linear action of the torus $T^{n-2}$ in general position, we prove that if the $(n-2)$-dimensional moment polytope $Q$ is simplicial, then the orbit space $\mathbb{C}P^n/T^{n-2}$ is homotopy equivalent to $\Sigma^{n-2} (\mathbb{C}P^n/\!\!/_{Ch}(\mathbb{C}^*)^{n-2})$. Therefore, we show the effectiveness and importance of studying the Chow quotient in toric topology of positive complexity.
\end{abstract}

\maketitle

\tableofcontents

\section{Introduction}

Toric topology \cite{BP} studies effective actions of the compact torus $T^n = (S^1)^n$ on manifolds $M^{2n}$. It is assumed that the manifold $M^{2n}$ is locally equivariantly homeomorphic to $\mathbb{C}^n$ equipped with the standard action of $T^n$, that a continuous $T^n$-invariant map $\mu \colon M^{2n} \to \mathbb{R}^n$ is introduced whose image is a convex $n$-dimensional polytope $P\subset \mathbb{R}^n$, and that the induced map $\widehat{\mu} \colon M^{2n}/T^n \to P$ is a homeomorphism. Such manifolds are called \emph{quasitoric}; they were introduced by M.~W.~Davis and T.~Januszkiewicz in 1991. They proved that any nonsingular projective toric variety $X$ with the corresponding algebraic torus $(\mathbb{C}^*)^n$-action, with respect to the induced $T^n$-action on $X$ and the moment map $\mu \colon X\to P$, is quasitoric. Therefore, quasitoric manifolds are a topological analogue of toric varieties. By definition, the \emph{complexity of an action} is the difference between half the dimension of the manifold and the dimension of the effectively acting group. The action of the torus $T^n$ on a quasitoric manifold $M^{2n}$ has complexity $0$.

In 2019, V.~M.~Buchstaber and S.~Terzi\'c \cite{BT1} introduced a class of manifolds $M^{2n}$ with an action of the torus $T^k$, where $k\le n$, which are called \emph{$(2n,k)$-manifolds}. The model example in this theory is the complex Grassmann manifold $G_{n,2}=G_2(\mathbb{C}^n)$ with the standard action of the torus $T^n$. This example was studied in detail in the series of papers \cite{NEWBT,BT2,BT3,BT4,BT5,BT6}. It was shown that, unlike quasitoric manifolds, the topology of the orbit space $G_{n,2}/T^n$ for $n\ge 4$ is much more complicated than that of a disk. Namely, Buchstaber and Terzi\'c constructed a model for $G_{n,2}/T^n$, which consists of
\begin{itemize}
\item the moment map $\mu \colon G_{n,2} \to \mathbb{R}^n$, whose image is the hypersimplex $\Delta_{n,2}$;
\item the $T^n$-invariant stratification $W_\sigma \subset G_{n,2}$, indexed by subsets $\sigma \subseteq \{(i,j)\mid 1\le i<j\le n\}$;
\item the admissible polytopes $P_\sigma \subseteq \Delta_{n,2}$ such that $\mu(W_\sigma) = \mathring P_\sigma$;
\item the spaces of parameters $F_\sigma = W_\sigma/(\mathbb{C}^*)^n$;
\item the canonical homeomorphisms $h_\sigma \colon W_\sigma/T^n \xrightarrow{\sim} \mathring P_\sigma \times F_\sigma$;
\item the universal space of parameters $\mathcal{F}_n$, which is a smooth compact manifold;
\item the virtual spaces of parameters $\widetilde F_\sigma \subset \mathcal{F}_n$ together with the structural projections $q_\sigma \colon \widetilde F_\sigma \to F_\sigma$.
\end{itemize}
Using the structural data of the model, Buchstaber and Terzi\'c constructed a continuous projection
$$H_n\colon \Delta_{n,2}\times \mathcal{F}_n \longrightarrow G_{n,2}/T^n,$$
which is compatible with the structural data of the model, that is, the composition
$$\mathring P_\sigma \times \widetilde F_\sigma \xrightarrow{H_n} W_\sigma/T^n  \xrightarrow{h_\sigma} \mathring P_\sigma \times F_\sigma$$
coincides with
$$\mathring P_\sigma \times \widetilde F_\sigma \xrightarrow{(\operatorname{id}, q_\sigma)} \mathring P_\sigma \times F_\sigma.$$
In particular, $G_{n,2}/T^n$ is homeomorphic to the quotient space $(\Delta_{n,2}\times \mathcal{F}_n)/_\sim$, where $\sim$ is the equivalence relation induced by $H_n$. The central object of the model is the universal space of parameters $\mathcal{F}_n$. Buchstaber and Terzi\'c constructed an explicit diffeomorphism between $\mathcal{F}_n$ and the Deligne--Mumford compactification $\overline{\mathcal{M}}_{0,n}$. According to M.~Kapranov \cite{Kapranov}, the Chow quotient $G_{n,2}/\!\!/_{Ch}(\mathbb{C}^*)^n$ is isomorphic to $\overline{\mathcal{M}}_{0,n}$. Therefore, in the case of $G_{n,2}$, one can interpret $\mathcal{F}_n$ as both $\overline{\mathcal{M}}_{0,n}$ and $G_{n,2}/\!\!/_{Ch}(\mathbb{C}^*)^n$. Using the projection $H_n$ for $n=4$, in \cite{BT4} the homeomorphism $G_{4,2}/T^4 \cong S^5$ was proved; for $n=5$, the computation of the integer homology $H_{*}(G_{5,2}/T^5;\mathbb{Z})$ in \cite{BT2} showed that $G_{5,2}/T^5$ is not a topological manifold.

The example of the standard action of $T^n$ on $G_{n,2}$ served as a model for constructing the system of axioms of the theory of $(2n,k)$-manifolds \cite{BT1}. An important structural datum of any $(2n,k)$-manifold $M^{2n}$ is the $T^k$-invariant \emph{stratification} $W_{\sigma} \subset M^{2n}$ and the associated convex polytopes $P_\sigma \subset P$, which are called \emph{admissible}, such that $\mu(W_\sigma) = \mathring P_\sigma$. As a rule, in the case of zero complexity of the $T^k$-action, the admissible polytopes $P_\sigma$ are faces of the moment polytope $P$. Although the strata $W_\sigma$ do not intersect, in the case of positive complexity of the $T^k$-action, the polytopes $P_\sigma$ may intersect each other along their relative interiors $\mathring P_\sigma$. It is precisely this circumstance that gives rise to nontrivial topology of the orbit space $M^{2n}/T^k$ when $k<n$. Nevertheless, from the axioms of $(2n,k)$-theory it follows that for each stratum $W_\sigma$ there exists a homeomorphism
$$h_\sigma \colon W_\sigma/T^k \xrightarrow{\sim} \mathring P_\sigma \times F_\sigma,$$
where $F_\sigma$ is the fiber of the trivial fiber bundle $F_\sigma \to W_\sigma/T^k \xrightarrow{\widehat{\mu}} \mathring P_\sigma$, which is called \emph{a space of parameters of the stratum $W_\sigma$}. Within the framework of $(2n,k)$-theory, in order to glue the spaces $W_\sigma/T^k \cong \mathring P_\sigma \times F_\sigma$ together into $M^{2n}/T^k$, we find a \emph{universal space of parameters} $\mathcal{F}$ and construct a surjective continuous map 
$$H\colon P\times \mathcal{F} \longrightarrow M^{2n}/T^k,$$
such that for the orbit space $W_{\sigma}/T^k$ there exists a \emph{virtual space of parameters} $\widetilde F_\sigma$, such that $H^{-1}(W_{\sigma}/T^k) = \mathring P_\sigma \times \widetilde F_\sigma$, and the restriction of $H$ to $\mathring P_\sigma \times \widetilde F_\sigma$ coincides with the composition
$$\mathring P_\sigma \times \widetilde F_\sigma \xrightarrow{(\operatorname{id},q_\sigma)} \mathring P_\sigma \times F_\sigma \xrightarrow{h^{-1}_\sigma} W_\sigma/T^k,$$
for some continuous maps $q_\sigma \colon \widetilde{F}_\sigma \to F_\sigma$. Thus, the Buchstaber--Terzi\'c orbit space model consists not only of the continuous projection $H\colon P\times \mathcal{F} \to M^{2n}/T^k$, but also of the structural homeomorphisms $h_\sigma \colon W_\sigma/T^k \to \mathring P_\sigma \times F_\sigma$ and the structural projections $q_\sigma \colon \widetilde F_\sigma \to F_\sigma$, with which this projection $H$ is compatible.

To construct the projection $H_n$ for the Grassmann manifolds $G_{n,2}$, Buchstaber and Terzi\'c used the following method. In 1986, M.~Goresky and R.~MacPherson \cite{GoreskyMacPherson} proposed a decomposition of the moment polytope into disjoint \emph{chambers} $C_{\omega}$ as a refinement of the relative interiors of the admissible polytopes $P_\sigma$. Buchstaber and Terzi\'c \cite{BT3}, by induction on $n\in \mathbb{N}$, described the chamber decomposition of the hypersimplex $\Delta_{n,2}$ using \emph{the hyperplane arrangement} $\mathcal{A}_n$ in $\mathbb{R}^n$. Then, with each chamber $C_{\omega}$ in $\Delta_{n,2}$, they associated \emph{a space of parameters $F_{\omega}$ of the chamber $C_{\omega}$} such that there exists a homeomorphism
$$h_{\omega}\colon \widehat{\mu}^{-1}(C_{\omega}) \xrightarrow{\sim} C_{\omega}\times F_{\omega}.$$
Using the specifics of the arrangement $\mathcal{A}_n$, for each chamber a continuous surjection was constructed
$$p_\omega \colon \mathcal{F}_n \longrightarrow F_{\omega}.$$
Then, on each piece $C_{\omega} \times \mathcal{F}_n$ of $\Delta_{n,2}\times \mathcal{F}_n$, the map $H_n$ was given by the explicit formula
$$H_n(x,Z) = h^{-1}_{\omega}\big(x,p_{\omega}(Z)\big).$$
Thus, the Buchstaber--Terzi\'c orbit space model for $G_{n,2}/T^n$ was realized by purely topological and combinatorial methods.

In 1991, by M.~Kapranov, A.~Zelevinsky, and B.~Sturmfels \cite{KapranovSZ} and independently by Y.~Hu \cite{HuThesis}, in the context of the algebraic torus $(\mathbb{C}^*)^n$ action on an arbitrary projective variety $X$, \emph{the Chow quotient} $X/\!\!/_{Ch}(\mathbb{C}^*)^n$ was introduced. One of the key algebro-geometric properties of this quotient is the existence of the canonical dominant surjective algebraic morphism $X/\!\!/_{Ch}(\mathbb{C}^*)^n \to X/\!\!/_{L}(\mathbb{C}^*)^n$ to the GIT quotient with an arbitrary $(\mathbb{C}^*)^n$-linearized ample line bundle $L$ over $X$. In \cite{SuessILP}, H.~S\"u\ss, following Goresky and MacPherson \cite{GoreskyMacPherson}, constructs a continuous map $P\times X/\!\!/_{Ch}(\mathbb{C}^*)^n \to X/T^n$. Thus, S\"u\ss\ observes that the Chow quotient $X/\!\!/_{Ch}(\mathbb{C}^*)^n$ is a natural candidate for the universal space of parameters $\mathcal{F}$.

The first part of this paper is related to an explicit construction of the Buchstaber--Terzi\'c model for the action of the torus $T^n$ on a nonsingular projective variety $X\subseteq \mathbb{C}P^N$ arising from the action of the algebraic torus $(\mathbb{C}^*)^n$ on $X$, which extends equivariantly to an action of $(\mathbb{C}^*)^n$ on $\mathbb{C}P^N$. Moreover, we assume that the weights of the $(\mathbb{C}^*)^n$-action are in general position, see Assumption \ref{assumption}. We prove that, under these data, one can recover all the structural data of the Buchstaber--Terzi\'c orbit space model for $X/T^n$. That is, we fix the moment map $\mu \colon X\to \mathbb{R}^n$, whose image is the moment polytope $P$, the stratification $W_\sigma \subseteq X$, and construct the canonical homeomorphisms $h_\sigma \colon W_\sigma/T^n \xrightarrow{\sim} \mathring P_\sigma \times F_\sigma$. We prove that the Chow quotient $X/\!\!/_{Ch}(\mathbb{C}^*)^n$ can be taken as the universal space of parameters $\mathcal{F}$. Using the canonical dominant algebraic morphism $X/\!\!/_{Ch}(\mathbb{C}^*)^n \to X/\!\!/_{L}(\mathbb{C}^*)^n$ to the GIT quotient with an arbitrary $(\mathbb{C}^*)^n$-linearized ample line bundle $L$ over $X$, for each chamber $C_\omega$ we construct a continuous projection $p_\omega \colon \mathcal{F} \to F_\omega$. Thus, using the methods of Geometric Invariant Theory (GIT) \cite{MumfordFogartyKirwan} and its relation to the Chow quotient \cite{Kapranov}, we generalize the construction of the Buchstaber--Terzi\'c model for $G_{n,2}/T^n$ to $X/T^n$. We find that the algebraic varieties
$$\widetilde F_\sigma = \{ Z\in X/\!\!/_{Ch}(\mathbb{C}^*)^n\mid \operatorname{supp}Z\cap W_\sigma \ne \varnothing\}$$
serve as the virtual spaces of parameters, while the algebraic morphisms
$$q_\sigma = p_\omega|_{\widetilde F_\sigma} \quad \text{for all}\quad F_\sigma \subseteq F_\omega$$
serve as the structural projections $q_\sigma \colon \widetilde F_\sigma \to F_\sigma$. From this structural data we can recover the projection
$$H\colon P\times X/\!\!/_{Ch}(\mathbb{C}^*)^n \longrightarrow X/T^n.$$
Therefore, the Chow quotient $X/\!\!/_{Ch}(\mathbb{C}^*)^n$ plays a significant role in toric topology of positive complexity.
If $X$ is a projective toric variety with respect to the $(\mathbb{C}^*)^n$-action, the Chow quotient $X/\!\!/_{Ch}(\mathbb{C}^*)^n$ is a point, and $H \colon P \to X/T^n$ is a homeomorphism with inverse map $\widehat{\mu} \colon X/T^n \to P$. Thus, our result can be viewed as a generalization of the result of Davis and Januszkiewicz. In Section \ref{model data} we present the necessary background from Symplectic Geometry, Geometric Invariant Theory, and its relation to the Chow quotient; then we introduce the stratification $W_\sigma$ on $X$ and construct the canonical homeomorphisms $h_\sigma$; and finally we define the chambers $C_\omega$ and construct the corresponding canonical homeomorphisms $h_\omega$. In Section \ref{main} we state and prove our main result, that is, we construct the Buchstaber--Terzi\'c model.

The second part of this paper, Section \ref{Subtorisection}, consists in a deeper study of the orbit spaces $X/T^k$ for the action of the compact torus $T^k$ arising from the action of an algebraic subtorus $(\mathbb{C}^*)^k$ in general position in the dense torus $(\mathbb{C}^*)^n$ of a projective toric variety $X$ over the moment polytope $P$. According to Kapranov, Zelevinsky, and Sturmfels \cite{KapranovSZ}, in this case the normalization $\mathcal{F}^{\nu}=(X/\!\!/_{Ch}(\mathbb{C}^*)^k)^{\nu}$ of the Chow quotient $\mathcal{F} = X/\!\!/_{Ch}(\mathbb{C}^*)^k$, equipped with the action of the residual torus $(\mathbb{C}^*)^n/(\mathbb{C}^*)^k$, is a projective toric variety over the \emph{fiber polytope} $P_\pi$ with respect to the projection $\pi \colon P \to Q$, where $Q$ is the moment polytope for the $(\mathbb{C}^*)^k$-action on $X$. Fiber polytopes are well known in the theory of convex polytopes \cite{Ziegler}. The morphisms $p^{\nu}_\omega \colon \mathcal{F}^{\nu} \to F_\omega$ are toric morphisms, which were studied in detail by Y.~Hu, C.-H.~Liu, and S.-T.~Yau in \cite{HuLiuYau}. A description of the fibers of these morphisms allowed us to describe completely the virtual spaces of parameters $\widetilde F^{\nu}_\sigma$ and the structure projections $\widetilde F^{\nu}_\sigma \to F_\sigma$. Namely, we show that for each admissible set $\sigma$ there exists an algebraic splitting isomorphism $\widetilde F^{\nu}_\sigma \cong F_\sigma \times Y_\sigma$, where $Y_\sigma$ is an algebraic variety homeomorphic to the gluing of toric varieties recovered from $\sigma$ and the normal fan $\Sigma_\pi$ of the fiber polytope $P_\pi$. And with respect to this isomorphism the structure projections $\widetilde F^{\nu}_\sigma \to F_\sigma$ become simply the projection onto the first factor of the splitting. Thus, the Buchstaber--Terzi\'c model for the orbit space $X/T^k$ is described exclusively in terms of the moment polytope $Q$ and the fiber polytope $P_\pi$. We also single out the subclass of actions of algebraic tori $(\mathbb{C}^*)^k$ on projective spaces $X=\mathbb{C}P^n$. In this case the fiber polytope $P_\pi$ is known as the \emph{secondary polytope} \cite{GelfandZelevinskyKapranovHyp, GelfandZelevinskyKapranovDokl}. In toric topology of positive complexity, actions of complexity one are well studied, see \cite{Ayzenberg, KarshonTolman, Cherepanov}. It turns out that for a compact connected symplectic $2n$-dimensional manifold with an effective Hamiltonian action of the compact torus $T^{n-1}$, the orbit space is homeomorphic to the sphere $S^{n+1}$ provided that at each fixed point every sub-collection containing no more than $n-1$ isotropy weights is linearly independent. For example, as was shown by Buchstaber and Terzi\'c, there is a homeomorphism $G_{4,2}/T^4 \cong S^5$. Actions of complexity two have more complicated topology. For example, in \cite{BT2} Buchstaber and Terzi\'c showed that $G_{5,2}/T^5$ is homotopy equivalent to the space which is obtained by attaching the disc $D^8$ to the space $\Sigma^4 \mathbb{R}P^2$ along a generator of the group $\pi_7(\Sigma^4\mathbb{R}P^2) = \mathbb{Z}_4$. In the case of the projective space $\mathbb{C}P^n$ with an effective linear action of the torus $T^{n-2}$ in general position, using the Buchstaber--Terzi\'c orbit space model with universal space of parameters $\mathcal{F} =  \mathbb{C}P^n/\!\!/_{Ch}(\mathbb{C}^*)^{n-2}$, we prove that if the $(n-2)$-dimensional moment polytope $Q$ is simplicial, then the orbit space $\mathbb{C}P^n/T^{n-2}$ is homotopy equivalent to $\Sigma^{n-2} \mathcal{F}$.

\section{Quotients, Moment Maps, Stratifications and Grassmannians} \label{model data}

\subsection{GIT Quotient}
Let $X$ be a projective variety equipped with an action of a reductive group $G$. In algebraic geometry, the orbit space $X/G$ generally behaves poorly: the orbit space $X/G$ may fail to have good geometric properties. In particular, its topology may be non-Hausdorff, since distinct $G$-orbits may have intersecting closures, so that they cannot be separated from each other by open sets.

The main idea of GIT is not to try to take the quotient of the whole variety $X$ at once. First, one chooses an ample line bundle $L$ over $X$ and an action of the group $G$ on its total space, compatible with the action on $X$ and linear on the fibers. Such an additional action is called a $G$-\emph{linearization}. Using $G$-invariant sections of powers $L^{\otimes m}$, one singles out the set of \emph{semistable points}
$$X^{ss}(L):=\{ x\in X \; |\; \text{there exist} \ m>0,\; s\in H^{0}(X;L^{\otimes m})^G,\; s(x)\ne 0\}.$$
Then, among the orbits in $X^{ss}(L)$, one singles out the closed orbits, which are precisely the points of the GIT quotient $X/\!\!/_{L}G$.

One of the main results of GIT is that for a reductive group this process has an algebro-geometric description. Consider the graded $\mathbb{C}$-algebra of sections
$$
A=\bigoplus_{m\geq 0}H^0(X;L^{\otimes m}),
$$
then the graded $\mathbb{C}$-algebra of $G$-invariant sections
$$
A^G=\bigoplus_{m\geq 0}H^0(X;L^{\otimes m})^G
$$
is finitely generated, and the GIT quotient is realized as
$$
X/\!\!/_{L}G =\operatorname{Proj} A^G.
$$
Thus, the GIT quotient depends on the choice of an ample line bundle $L$ and the choice of a $G$-linearization.

\begin{proposition}
For the GIT quotient $X/\!\!/_{L}G$, there is a canonical $G$-invariant algebraic morphism
$$q_{L} \colon X^{ss}(L) \longrightarrow X/\!\!/_{L}G,$$
such that each fiber of $q_{L}$ contains a unique closed $G$-orbit, but may also contain non-closed orbits. We will call $q_L$ the \emph{canonical GIT morphism}.    
\end{proposition}

The construction of the canonical GIT morphism can be done as follows. For each homogeneous element $f\in A^G_m$, $m>0$, consider the principal open set
$$X_f = \{x\in X\;|\; f(x) \ne 0\}.$$
Since $f$ is $G$-invariant, the set $X_f$ is $G$-invariant. Moreover, by the definition of semistability, the open sets $X_f$ cover $X^{ss}(L)$:
$$
X^{ss}(L)=\bigcup_{f\in A^G_{>0}}X_f.
$$
Consider the localization $A^G_f$, that is, we allow division by powers of the element $f$ in the ring $A^G$. In this localization consider the degree $0$ part:
$$(A^G_f)_0 = \Big \{ \frac{g}{f^k} \; \Big | \; \deg g =km \Big \}.$$
Then $U_f:=\operatorname{Spec} (A^G_f)_0$ is the standard affine chart on $\operatorname{Proj} A^G$. Now, the inclusion homomorphism
$$(A^G_f)_0 \longhookrightarrow (A_f)_0$$
defines a map
$$q_f \colon X_f \longrightarrow U_f,$$
which assigns to each point $x\in X_f$ the kernel of the evaluation homomorphism $\operatorname{ev}_x \colon (A^G_f)_0 \to \mathbb{C}$ at the point $x$. Finally, the maps $q_f$ glue together to the desired map $q_{L} \colon X^{ss}(L) \to \operatorname{Proj} A^G$.

The $G$-invariance of $q_{L}$ is obvious from the construction. The existence of a unique closed $G$-orbit in each fiber follows from the following local fundamental algebraic lemma.
\begin{lemma}
Let $G$ be a reductive algebraic group acting on a finitely generated $\mathbb{C}$-algebra $A$. Then each fiber of the map
$$q\colon \operatorname{Spec} A \longrightarrow \operatorname{Spec} A^G$$
contains a unique closed $G$-orbit in the affine variety $\operatorname{Spec} A$.
\end{lemma}

\subsection{Chow Quotient}

The Chow quotient $X/\!\!/_{Ch}G$, in contrast, is defined canonically and depends only on the action of the reductive group $G$ on the projective variety $X\subseteq \mathbb{C}P^N$. We follow Kapranov \cite{Kapranov} for the definition.

Let us first define the \emph{Chow varieties}. Recall that an \emph{algebraic $r$-dimensional cycle in $\mathbb{C}P^N$} is a finite integer linear combination
$$C = \sum_i m_iC_i,\quad m_i \ge 0,$$
where $C_i$ is an irreducible projective subvariety in $\mathbb{C}P^N$. The \emph{degree} of a cycle $C = \sum_i m_iC_i$ is defined as:
$$
\deg(C) = \sum_i m_i\deg(C_i).
$$
The set $\operatorname{Chow}_{r,d}(\mathbb{C}P^N)$ of all algebraic $r$-dimensional cycles of degree $d$ in $\mathbb{C}P^N$ is called the \emph{Chow variety for $\mathbb{C}P^N$}. The variety structure on $\operatorname{Chow}_{r,d}(\mathbb{C}P^N)$ arises from the fact that to each irreducible closed subvariety $Y \subseteq \mathbb{C}P^{N}$ of degree $d$ one can associate the \emph{space of secants}
$$S(Y) := \{ Z\in G_{N+1,N-r}\; |\; \mathbb{C}P(Z)\cap Y \ne \varnothing\},$$
which is an irreducible hypersurface in the Grassmann manifold $G_{N+1,N-r}=G_{N-r}(\mathbb{C}^{N+1})$ of the same degree as $Y$. Hence, $S(Y)$ is the zero locus of a homogeneous polynomial $R_Y\in B_d$, unique up to a nonzero scalar, where $B_d$ denotes the space of homogeneous polynomials of degree $d$ in the Pl\"ucker coordinates on $G_{N+1,N-r}$. The form $R_Y$ is called the \textit{Chow form} of the subvariety $Y \subseteq \mathbb{C}P^N$. We define the Chow form of an arbitrary $r$-dimensional algebraic cycle $C = \sum_i m_iC_i$ of degree $d$ in the projective space $\mathbb{C}P^N$ as the product of the Chow forms of the components $C_i$ with multiplicities $m_i$:
$$
R_{C} = \prod_iR_{C_i}^{m_i}.
$$
By the Chow--van der Waerden theorem, the set of Chow forms is a closed subvariety in $\mathbb{C}P(B_d)$.

For a projective algebraic variety $X\subseteq \mathbb{C}P^N$, an algebraic cycle is defined similarly to the case of the projective space $\mathbb{C}P^N$ as a formal nonnegative integer linear combination of irreducible subvarieties in $X$. Each irreducible component $C_i$ of an $r$-dimensional algebraic cycle $\sum m_i C_i$ is a (possibly singular) complex variety. Hence, it defines a fundamental homology class $[C_i]\in H_{2r}(X;\mathbb{Z})$. The whole cycle $C$ gives rise to a homology class
$$\delta:=\sum_i m_i [C_i].$$
The \emph{Chow variety $\operatorname{Chow}_\delta(X)$ for $X$} is the set of algebraic cycles in $X$ with homology class $\delta$. The embedding $X \hookrightarrow \mathbb{C}P^N$ induces an embedding $\operatorname{Chow}_{\delta}(X) \hookrightarrow \operatorname{Chow}_{r, d}(\mathbb{C}P^N)$ for some $r$ and $d$, and endows the set $\operatorname{Chow}_{\delta}(X)$ with the structure of a projective algebraic variety.

Now we are ready to define the Chow quotient $X/\!\!/_{Ch}G$. The closure of a general $G$-orbit is an algebraic cycle in $X$ with homology class $\delta$. Observe that $\delta$ does not depend on the choice of a general orbit. Let $W$ be an open dense subset of points of $X$ lying in $G$-orbits of general position. Consider the map
$$
\iota: W / G \longrightarrow \operatorname{Chow}_{\delta}(X),\quad G x \longmapsto \overline{G x}.
$$
By definition, the \emph{Chow quotient} $X/\!\!/_{Ch}G$ is the Zariski closure $\overline{\iota(W/G)}$ in $\operatorname{Chow}_{\delta}(X)$.

\subsection{Moment Map and Symplectic Reduction}

From now on, we assume that $G$ is chosen to be the \emph{algebraic torus} $(\mathbb{C}^*)^n$. As is well known, its compact form $K$ is the \emph{compact torus} $T^n = (S^1)^n$. Let $X$ be a non-singular projective variety equipped with a $G$-action and with a $G$-linearization on an ample line bundle $L$. 

We start with the construction of the \emph{moment map} for the symplectic action of $K$ on $X$ equipped with the symplectic form $\omega\in \Omega^2(X)$. By definition, a \emph{moment map} on $X$ is a smooth $K$-invariant map 
$$\mu \colon X \longrightarrow \mathfrak{t}^*,$$
where $\mathfrak{t}$ is the trivial Lie algebra of $K$, such that 
$$d \big{<} \mu, v \big{>} = -\iota_{X_v} \omega,$$
where $X_v$ is the fundamental vector field corresponding to $v\in \mathfrak{t}$. Observe that $\mu$ is defined up to additive constant $c\in \mathfrak{t}^*$. Using a $G$-linearized line bundle $L$, one can get rid of this freedom by canonically associating with it a moment map $\mu_L$.

Let $L^{\otimes m}$ be a very ample line bundle for some $m\in \mathbb{N}$. Hence, it defines an embedding 
$$i\colon X\longhookrightarrow \mathbb{C}P(V^*),$$
where $V = H^0(X;L^{\otimes m})$. Since $L$ is $G$-linearized, it follows that $L^{\otimes m}$ can be canonically $G$-linearized as well. Observe that a $G$-linearization gives rise to a $G$-action on the vector space $V$, and hence on $V^*$. Recall that a $G$-action on $L$ is linear on fibers. It follows that the $G$-action on $V$ is actually a representation, and the $G$-action on $V^*$ is its dual. Therefore, we get a $G$-action on the projective space $\mathbb{C}P(V^*)$. Observe that under the considered $G$-actions, the embedding $i$ is $G$-equivariant.

As is well known, a representation of a torus is diagonalizable, that is, it decomposes into a direct sum of one-dimensional representations. Choose a basis $e_0,\ldots, e_N$ in $V^*$ such that $V^*_i=\operatorname{span}\{e_i\}$ are the one-dimensional components of the representation $V^*$. We obtain homogeneous coordinates $[z_0:\ldots : z_N]$ for $\mathbb{C}P(V^*) \cong \mathbb{C}P^N$. On each component $V^*_i$ the representation is given by multiplication by a character $\chi_i$:
$$g\cdot e_i = \chi_i(g) e_i,\quad i=0,\ldots, N.$$
Thus, on the homogeneous coordinates $[z_0:\ldots : z_N]$ the $G$-action has the form
\begin{equation}\label{actiononCPN}
g\cdot [z_0:\ldots:z_N] = [\chi_0(g)z_0:\ldots : \chi_N(g) z_N].
\end{equation}
Each torus character $\chi$ has the form 
$$
\chi(t_1,\ldots, t_n)=t^{\alpha_1}_1\cdots t^{\alpha_n}_n,\quad (\alpha_1,\ldots, \alpha_n)\in \mathbb{Z}^n.
$$
Hence, for each character $\chi_i$, $0\le i\le N$, there are defined vectors $\alpha_i:=(\alpha_{i1},\ldots, \alpha_{in})\in \mathbb{Z}^n$, which are known as the \emph{weights of the representation} $V^*$. 

Fix a $K$-invariant Hermitian form $h$ on $V^*$. This form defines the Fubini--Study form $\omega_{FS}$ on $\mathbb{C}P(V^*) = \mathbb{C}P^N$. On the affine chart $U_i = \{ z_i \ne 0\}$ the form $\omega_{FS}$ is given by the following formula
$$\omega_{FS} = i \partial \overline{\partial} \log \|z\|_h^2,\quad \text{where}\quad z = (z_0,\ldots, z_{i-1},1,z_{i+1},\ldots, z_N) \in \mathbb{C}^{N+1}.$$
From the $K$-invariance of the form $h$ it follows that the spaces $V^*_i$ and $V^*_j$ with distinct weights $\alpha_i \ne \alpha_j$ must be orthogonal. Indeed, for vectors $e_i$ and $e_j$ and arbitrary $t\in K$ we have
$$h(e_i,e_j) = h(t\cdot e_i, t\cdot e_j) = \chi_i(t) \overline{\chi_j(t)} \; h(e_i,e_j).$$
Therefore, either $h(e_i,e_j) = 0$, or $\chi_i(t) \overline{\chi_j(t)} = 1$ for any $t\in K$. Since $K=T^n$, the latter is possible only if $\chi_i = \chi_j$. Using the Gram--Schmidt orthogonalization in the direct sum of the subspaces corresponding to each weight $\alpha_0,\ldots, \alpha_N$, we can change the basis $e_0,\ldots,e_N$ so that it is orthonormal with respect to $h$ and, at the same time, the $G$-action on $\mathbb{C}P^N$ is given by the same characters $\chi_0,\ldots, \chi_N$. Therefore, in this basis the Fubini--Study form $\omega_{FS}$ is standard, i.e. on the chart $U_i$ we have
$$\omega_{FS} = i\partial \overline{\partial} \log \Big ( 1 + \sum_{j\ne i}|z_j|^2 \Big).$$
One can show that $\omega_{FS}$ is a symplectic form on $\mathbb{C}P^N$ and the $K$-action on $\mathbb{C}P^N$ is symplectic, since $h$ is $K$-invariant. We define a symplectic form $\omega$ on $X$ as the restriction $i^*\omega_{FS}$.

Let $U(N+1)$ be the unitary group of $\mathbb{C}^{N+1}$ and $\mathfrak{u}(N+1)$ the corresponding Lie algebra. As is well known, $\mathfrak{u}(N+1)$ consists of skew-Hermitian linear operators on $\mathbb{C}^{N+1}$. Consider the moment map
$$\Phi\colon \mathbb{C}P^N \longrightarrow \mathfrak{u}(N+1)^*$$
for the induced $U(N+1)$-action on $\mathbb{C}P^N$, defined by the formula
$$
\Phi(z)(\xi) = \frac{\big{<} \hat{z}, \, \xi( \hat{z}) \big{>}}{i \, \|\hat{z}\|^2},\quad \xi \in \mathfrak{u}(N+1),
$$
and $\hat z\in \mathbb{C}^{N+1}$ is an arbitrary lifting of $z \in \mathbb{C}P^{N}$ under the quotient projection $\mathbb{C}^{N+1}\setminus 0\to \mathbb{C}P^N$. Finally, we define $\mu_{L^{\otimes m}} \colon X \to \mathfrak{t}^*$ by the commutativity of the following diagram
$$
\xymatrix{
X \ar[r]^{i} \ar[d]_{\mu_{L^{\otimes m}}} & \mathbb{C}P^N \ar[d]^{\Phi} \\
\mathfrak{t}^* & \mathfrak{u}(N+1)^* \ar[l]
}
$$
One can show that $\mu_{L^{\otimes m}}$ is a well-defined moment map. Writing this map in homogeneous coordinates $[z_0:\ldots:z_N]$ on $\mathbb{C}P^N$, we obtain
\begin{equation}\label{momentmapformula}
    \mu_{L^{\otimes m}}[z_0:\cdots:z_N] = \sum^{N}_{i=0}\alpha_i \frac{|z_i|^2}{\sum^{N}_{j=0} |z_j|^2},\quad [z_0:\cdots:z_N]\in X
\end{equation}
Here we have identified $\mathfrak{t}^*$ with $\mathbb{R}^{n}$ using the dual basis to $e_1,\ldots, e_n$.

Now we will discuss how the moment map $\mu_{L^{\otimes m}}$ changes when the $G$-action on the very ample line bundle $L^{\otimes m}$ is varied. Let $\gamma$ denote the $G$-action on $L^{\otimes m}$ and let $L^{\otimes m}(\gamma) := (L^{\otimes m},\gamma)$ denote the corresponding $G$-linearization for $L^{\otimes m}$. Recall that each $G$-linearization $\gamma$ for $L^{\otimes m}$ defines a $G$-representation on $V^* \cong \mathbb{C}^{N+1}$; we denote it by $\hat \gamma$. Consider two different linearizations $L({\gamma})$ and $L( \gamma')$. From the projectivity of the variety $X$ it follows that 
$$\hat \gamma'(t) = \chi_c(t)\hat{\gamma}(t)$$ 
for some torus character $\chi_c$ corresponding to a weight $c\in \mathbb{Z}^n \subset \mathfrak{t}^*$. Then, for simplicity, we will use the notation $L^{\otimes m}$ and $(L^{\otimes m})_c$ for the linearizations $L^{\otimes m}(\gamma)$ and $L^{\otimes m}(\gamma')$, respectively. From the definition of the moment map $\mu_{L^{\otimes m}}$ it follows that 
$$\mu_{(L^{\otimes m})_c} = \mu_{L^{\otimes m}} + c.$$

Finally, for the ample line bundle $L$, its very ample power $L^{\otimes m}$, and a character $\chi_c$, we define the moment map $\mu_{L_{c/m}} \colon X \to \mathfrak{t}^*$ as follows:
\begin{equation}
\mu_{L_{c/m}} = \frac{1}{m}\mu_{(L^{\otimes m})_c} = \frac{1}{m}\mu_{L^{\otimes m}} + \frac{c}{m}. 
\end{equation}
In other words, we have defined the moment maps for ample line bundles and rational characters of the torus.

For a constructive description of the GIT quotient $X/\!\!/_{L}G$, it is necessary to find the semistable locus $X^{ss}(L)$, that is, to determine the property satisfied by the points of this locus. To do this, there are many criteria (called stability criteria), see, for example, \cite{MumfordFogartyKirwan}. For us, the key criterion will be the one related to the moment map $\mu_L$. Moreover, we also provide a description of \emph{polystable locus} $X^{ps}(L)$ of all points belonging to the closed orbits in $X^{ss}(L)$.

\begin{proposition}[\cite{MumfordFogartyKirwan}, Theorem 8.3]\label{momentmapcriterion}
A point $x\in X$ is
\begin{itemize}
    \item semistable, i.e. $x \in X^{ss}(L)$, if and only if $0 \in \mu_{L}(\overline{Gx})$.
    \item polystable, i.e. $x \in X^{ps}(L)$, if and only if $0 \in \mu_{L}(Gx)$.
\end{itemize}
\end{proposition}

In symplectic geometry, for an arbitrary moment map $\mu \colon X \to \mathfrak{t}^*$, the \emph{symplectic reduction} $X/\!\!/_{c}K$ at a regular value $c\in \mu(X)$ is defined as the orbit space $\mu^{-1}(c)/K$ endowed with a unique symplectic form $\omega'$ such that
$$p^* \omega' = i^* \omega,$$
where $p \colon\mu^{-1}(c) \to  \mu^{-1}(c)/K$ is the quotient projection and $i\colon \mu^{-1}(c) \hookrightarrow X$ is the inclusion.

\begin{theorem}[Kempf-Ness-Kirwan, \cite{KempfNess, MumfordFogartyKirwan}]\label{Kempf-Ness-Kirwan}
For an arbitrary weight $c \in \mathbb{Z}^n \subset \mathfrak{t}^*$ there is a homeomorphism
$$
(m\mu_{L_{c/m}})^{-1} (0)/K = \mu_{L^{\otimes m}}^{-1}(-c) / K \cong X/\!\!/_{(L^{\otimes m})_c}G.
$$
The homeomorphism is induced by the inclusion
$$(m\mu_{L_{c/m}})^{-1} (0) = \mu_{L^{\otimes m}}^{-1}(-c)  \longhookrightarrow X^{ss}((L^{\otimes m})_c)$$
and the GIT quotient map $q_{(L^{\otimes m})_c}$.
\end{theorem}
\begin{remark}
Note that if $-c$ is a regular value of the moment map $\mu_{L^{\otimes m}}$, we have a homeomorphism between the corresponding GIT and symplectic quotients:
$$
X/\!\!/_{-c}K \cong X/\!\!/_{(L^{\otimes m})_c}G. 
$$
\end{remark}

An important property of the moment map $\mu \colon X \to \mathfrak{t}^*$, which clarifies its relation to the action of the algebraic torus $G$ on the projective variety $X$, is the following

\begin{theorem}[Atiyah, Guillemin--Sternberg, \cite{Atiyah, Guillemin}]\label{convexity}
We have
\begin{itemize}
\item For any $x\in X$, image $P_x:=\mu(\overline{Gx})$ is a convex polytope in $\mathfrak{t}^{*}$. The vertices of the polytope $P_x$ are the images of the connected components in $X$ of the $K$-fixed points that intersect $\overline{Gx}$.
\item The map $\mu$ gives a bijection between the $p$-dimensional (over $\mathbb{C}$) $G$-orbits in $\overline{Gx}$ and the $p$-dimensional (over $\mathbb{R}$) open faces of the polytope $P_x$.
\item The map $\mu$ induces a homeomorphism $\hat{\mu}\colon \overline{Gx}/K \xrightarrow{\sim} P_x$.
\end{itemize}
\end{theorem}
This theorem is widely known as the \emph{convexity theorem}. The moment map image $P$ is known as the \emph{moment polytope}.

\subsection{Stratification of the Orbit Space for the Compact Torus Action}

We consider the actions of the algebraic torus $G=(\mathbb{C}^*)^n$ and the corresponding compact torus $K=T^n$ on the projective variety $X$. We assume that there are fixed an ample $(\mathbb{C}^*)^n$-linearized line bundle $L$ over $X$ and a number $m>0$ such that $L^{\otimes m}$ is very ample. This choice defines a $(\mathbb{C}^*)^n$-equivariant embedding $i\colon X \hookrightarrow \mathbb{C}P^N$. Moreover, by formula (\ref{actiononCPN}), the $(\mathbb{C}^*)^n$-action on $\mathbb{C}P^N$ is given by the characters $\chi_0,\ldots, \chi_N$ with weights $\alpha_0,\ldots,\alpha_N \in \mathbb{Z}^n$. Furthermore, to the very ample line bundle $L^{\otimes m}$ we link the moment map $\mu_{L^{\otimes m}} \colon X \to \mathbb{R}^n$ given by (\ref{momentmapformula}), while to the line bundle $L$ we associate the moment map $\mu_L = \frac{1}{m} \mu_{L^{\otimes m}}$ and a moment polytope $P=\operatorname{im} \mu_L$.

\begin{assumption}\label{assumption}
Among the weights $\alpha_0,\ldots, \alpha_N$, no weight lies in the convex hull of other weights.
\end{assumption}

From now on, we will assume that the last condition holds. Recall that $\mathbb{C}P^N = \mathbb{C}P(V^*)$, where $V=H^0(X;L^{\otimes m})$. From Assumption \ref{assumption} it follows that the weights $\alpha_i$ are pairwise distinct, and hence the representation $V^*$ splits into the direct sum $V^*_0 \oplus \ldots \oplus V^*_N$, where $V^*_i$ is the one-dimensional representation corresponding to the unique weight $\alpha_i$. Then the set of $T^n$-fixed points on $\mathbb{C}P^N$ consists of the points $\mathbb{C}P(V^*_i)$. With respect to the basis $e_0,\ldots,e_N$ such that $V^*_i = \operatorname{span}\{e_i\}$, the point $\mathbb{C}P(V^*_i)$ has homogeneous coordinates $p_i=[0:\cdots:0:1:0:\cdots:0]$, where $1$ is in the $i$-th position.

\begin{proposition}
The fixed points of the (algebraic or compact) torus action on $X$ are in one to one correspondence with the weights $\alpha_0,\ldots, \alpha_N$.
\end{proposition}
\begin{proof}
From the equivariance of the embedding $i\colon X \hookrightarrow \mathbb{C}P^N$ it follows that every fixed point in $X$ is a fixed point in $\mathbb{C}P^N$. We will show that each $p_i$ lies in $X$. Indeed, note that for any $i\in \{0,\ldots, N\}$, there exists a point $x_i=[z_0:\cdots:z_N]$ in $X$ such that $z_i\ne 0$, since no basis section of $V$ can vanish identically. By Assumption \ref{assumption} and formula (\ref{momentmapformula}), it follows that $v_i=\frac{1}{m}\alpha_i$ for $i=0,\ldots, N$ are pairwise distinct vertices of the moment polytope $P$. Hence, each vertex $v_i$ can be separated from the other vertices by a hyperplane in $\mathbb{R}^n \cong \mathfrak{t}^*$ defined by a linear functional $\xi \in \mathbb{Z}^n$. Now, consider the one-parameter subgroup 
$$\lambda_\xi(t) = \big(t^{\xi_1},\ldots, t^{\xi_n}\big ),\quad t\in \mathbb{C}^*.$$
Observe that
$$\lim_{t\to \infty} \lambda_{\xi}(t)\cdot x_i = p_i,$$
because $\langle \alpha_i,\xi \rangle > \langle \alpha_j,\xi \rangle$ for any $j \neq i$. Since $i: X \hookrightarrow \mathbb{C}P^N$ is a closed equivariant embedding, the limit $\lim_{t\to \infty} \lambda_{\xi}(t)\cdot x_i$ is contained in $X$.
\end{proof}


For any orbit $(\mathbb{C}^*)^nx$, where $x\in X$, the image $\mu_L(\overline{(\mathbb{C}^*)^nx})$ is a convex polytope by the convexity theorem. 
Let $\sigma \subseteq \{0,\ldots, N\}$ be such that
\begin{equation}\label{admissibleset}
p_i\in\overline{(\mathbb{C}^*)^nx} \quad \text{if and only if}\quad i\in \sigma.  
\end{equation}
Then $P_\sigma:=\mu(\overline{(\mathbb{C}^*)^nx})$ is the convex polytope spanned by the vertices $v_i=\mu_L(p_i)$ for $i\in \sigma$. We call $P_\sigma$ an \emph{admissible polytope}, and $\sigma$ an \emph{admissible set}.

For an admissible set $\sigma \subseteq \{0, \ldots, N\}$, following \cite{GoreskyMacPherson}, we define \emph{a stratum} $W_\sigma \subset X$ as
\begin{equation}\label{stratum}
W_\sigma := \bigcup_{\mu(\overline{(\mathbb{C}^*)^nx})=P_\sigma} (\mathbb{C}^*)^nx.
\end{equation}
Observe that the strata are torus-invariant and give a disjoint union $\bigsqcup_\sigma W_\sigma = X$. Moreover, by definition, $\mu(W_\sigma) = \mathring P_\sigma$.

\begin{remark}
For an arbitrary projective variety $X$, the introduced decomposition $X = \bigsqcup_{\sigma}W_{\sigma}$ may fail to satisfy the boundary axiom, that is, $\overline{W}_{\sigma} \setminus W_{\sigma}$ does not necessarily coincide with $\bigsqcup_{\tau} W_\tau$ for some admissible $\tau \ne \sigma$. For example, for the standard action of the algebraic torus $(\mathbb{C}^*)^7$ on the complex Grassmann manifold $G_{7,3}$, Gelfand and Serganova \cite{GelfandSerganova} showed that the boundary axiom fails for the stratification in the sense of the definition above.
\end{remark}

On $\mathbb{C}P^N$ there is a canonical stratification induced by the standard homogeneous coordinates $[z_0:\cdots:z_N]$. For any $\sigma \subseteq \{0,\ldots,N\}$, not necessarily admissible, we define the stratum
$$\widetilde W_\sigma := \{ [z_0:\cdots:z_N]\; |\; z_i \ne 0 \; \text{if and only if}\; i\in \sigma\}.$$
As is easy to see, the strata $\widetilde W_\sigma$ are pairwise disjoint and give a decomposition of $\mathbb{C}P^N$. Moreover, each stratum is invariant under the considered compact and algebraic torus actions on $\mathbb{C}P^N$.

\begin{proposition}\label{stratumXCPN}
For any admissible set $\sigma$ we have
$$W_\sigma = \widetilde W_\sigma \cap X.$$
\end{proposition}
\begin{proof}
Let us show that $W_\sigma \supseteq \widetilde W_\sigma \cap X$. Indeed, let $(\mathbb{C}^*)^nx$ be the orbit of a point $x\in X$ lying in $\widetilde W_\sigma$, and let $x=[z_0:\cdots:z_N]$. From formula (\ref{momentmapformula}) it follows that $\mu_L(\overline{(\mathbb{C}^*)^nx})$ equals the convex hull of the vertices $v_i$ for all $i\in \sigma$, that is, $P_\sigma$. Hence, $x\in W_\sigma$. Now let us prove the inclusion $W_\sigma \subseteq \widetilde W_\sigma \cap X$. Let $x\in W_\sigma$ and $x=[z_0:\cdots:z_N]$. Assume $x\notin \widetilde W_\sigma$. By formula (\ref{momentmapformula}), the polytope $\mu_{L}(\overline{\widetilde W_{\sigma} \cap X})$ is the convex hull of the points $\frac{1}{m}\alpha_i$ for $i\in \sigma$, that is $P_\sigma$. Since $x \notin \widetilde W_\sigma$, the set of indices $i$ for which $z_i \ne 0$ is different from $\sigma$. Hence, by formula (\ref{momentmapformula}), the polytope $\mu(\overline{(\mathbb{C}^*)^n x})$ is the convex hull of the points $\frac{1}{m}\alpha_i$ with the set of indices different from $\sigma$. Therefore, by Assumption \ref{assumption}, we get $\mu(\overline{(\mathbb{C}^*)^n x}) \neq \mu(\overline{\widetilde W_{\sigma} \cap X})$, a contradiction.
\end{proof}

From the local closedness (in the Zariski topology) of the sets $\widetilde W_\sigma$ we obtain 

\begin{corollary}
Every stratum $W_\sigma$ is a quasiprojective variety in $\mathbb{C}P^N$.
\end{corollary}

\begin{proposition}\label{stabilazercoincide}
Every point of the stratum $W_\sigma$ has the same (algebraic or compact) torus stabilizer.
\end{proposition}
\begin{proof}
Let $(\mathbb{C}^*)^nx \subseteq W_\sigma$ and let $[z_0:\cdots :z_N]$ be its homogeneous coordinates in $\mathbb{C}P^N$. From formula (\ref{actiononCPN}) it follows that the stabilizer $(\mathbb{C}^*)^n_x$ of the point $x$ is the intersection of the kernels of the characters $\chi_i\chi_s^{-1}$ for some fixed $s \in \sigma$ and for all $i\in \{0,\ldots,N\}$ such that $z_i \ne 0$. From the previous proposition it follows that the indices $i$ form the set $\sigma$, that is,
$$(\mathbb{C}^*)^n_x = \bigcap_{i\in \sigma} \ker (\chi_i\chi_s^{-1}).$$
But the right-hand side does not depend on $x$, which proves the claim. For the compact torus, the argument is analogous.
\end{proof}

By the $(\mathbb{C}^*)^n$-invariance of the strata, there are well-defined orbit spaces
$$F_\sigma:=W_\sigma/(\mathbb{C}^*)^n.$$
We call $F_\sigma$ a \emph{space of parameters of the stratum $W_\sigma$}. 

\begin{lemma}\label{kirwanlemma1}
If $x\in \mu^{-1}_{L}(c)$ then $(\mathbb{C}^*)^nx \cap \mu^{-1}_{L}(c) = T^nx$.
\end{lemma}
\begin{proof}
Let $x\in W_\sigma \cap \mu^{-1}_{L}(c)$ and $c\in \mathring P_\sigma$. By the definition of an admissible polytope, $\mu((\mathbb{C}^*)^nx) = \mathring{P}_\sigma$. From the $T^n$-invariance of $\mu_{L}$ it follows that $T^n x \subseteq \mu^{-1}_{L}(c)$. By the convexity theorem, the moment map induces a homeomorphism $(\mathbb{C}^*)^nx/T^n \to \mathring P_\sigma$. Therefore, in the fiber $\mu^{-1}_{L}(c)$ there are no other $T^n$-orbits distinct from $T^n x$.  
\end{proof}
\begin{lemma}[\cite{Kirwan}, Lemma 7.3, Remark 7.5]\label{kirwanlemma2}
Let $x, y \in \mu_{L}^{-1}(c)$ and $x \notin T^ny$. Then $x$ and $y$ can be separated by two disjoint $(\mathbb{C}^*)^n$-invariant open neighborhoods in $X$.
\end{lemma}
\begin{proposition}\label{Hausdorff}
The space of parameters $F_\sigma$ is a Hausdorff space for all $\sigma$.
\end{proposition}
\begin{proof}
 Since $c \in \mathring{P}_{\sigma}$, we have $W_{\sigma} \cap \mu_{L}^{-1}(c) \neq \varnothing$. By Lemma \ref{kirwanlemma1}, $W_{\sigma} \subset (\mathbb{C}^*)^n\mu^{-1}_{L}(c)$. The quotient $(\mathbb{C}^*)^n\mu^{-1}_{L}(c) / (\mathbb{C}^*)^n$ is Hausdorff by Lemma \ref{kirwanlemma2}, and hence, by the inclusion $W_{\sigma} \subset (\mathbb{C}^*)^n\mu_{L}^{-1}(c)$, the quotient $W_{\sigma}/(\mathbb{C}^*)^n$ is Hausdorff.
\end{proof}


We obtain a stratification of the orbit space $X/T^n$ for the compact torus action, where the strata are $W_\sigma/T^n$ for all admissible $\sigma$:
$$X/T^n = \bigsqcup_\sigma W_\sigma/T^n.$$
Moreover, by the $T^n$-invariance of $\mu_L$, there is an induced map
$$\widehat{\mu}_L \colon X/T^n \longrightarrow \mathbb{R}^n.$$
In order to topologically describe the strata $W_\sigma/T^n$ using $P_\sigma$ and $F_\sigma$, we introduce the canonical projection
$$p_\sigma \colon W_\sigma/T^n \longrightarrow F_\sigma.$$
By Proposition \ref{stabilazercoincide}, for each stratum $W_\sigma$ there is the associated stabilizer $\mathbb{C}^*_\sigma$ of the algebraic torus $(\mathbb{C}^*)^n$. Thus, there arises a free action of the torus $(\mathbb{C}^*)^\sigma = (\mathbb{C}^*)^n/\mathbb{C}^*_\sigma$ on $W_\sigma$.
\begin{lemma}
The action of $(\mathbb{C}^*)^\sigma$ on $W_\sigma$ is proper, that is, the map
$$\theta\colon(\mathbb{C}^*)^\sigma \times W_\sigma \longrightarrow W_\sigma \times W_\sigma,\quad (t,x)\mapsto (t\cdot x,x)$$
is proper.
\end{lemma}
\begin{proof}
Recall that a map is called proper if the preimage of every compact set is compact. Since the group $(\mathbb{C}^*)^{\sigma}$ and the stratum $W_\sigma \subset \mathbb{C}P^N$ are metrizable spaces, in terms of sequences the properness of $\theta$ is expressed as follows: for any sequences $x_k \in W_\sigma$ and $t_k\in (\mathbb{C}^*)^{\sigma}$, if $x_k \to x$ and $t_k \cdot x_k \to y$ in $W_\sigma$ as $k\to \infty$, then $t_k$ has a convergent subsequence. Let $m=\dim_{\mathbb{C}} (\mathbb{C}^*)^\sigma$ and
$$t_k = (t^1_k,\ldots, t^m_k) \quad \text{and} \quad x_k = [z^k_0:\cdots:z^k_N] \to x=[z_0:\cdots:z_N]\; \text{as}\; k\to \infty.$$
Observe that the sequence $t_k\cdot x_k$ is equivalent to $t_k\cdot x$ as $k\to \infty$, since for all $i\in \sigma$ we have $z^k_i,z_i\ne 0$ and
$$\frac{\chi_i(t_k) z^k_i}{\chi_i(t_k) z_i} = \frac{z^k_i}{z_i} \to 1\quad \text{as}\quad k\to \infty.$$
Therefore, $t_k\cdot x$ tends to $y$ as $k\to \infty$. 

In the standard homogeneous coordinates on $\mathbb{C}P^N$, the terms of the sequence $t_k\cdot x$ are written as follows:
$$t_k\cdot x = [\chi_0(t_k)z_0:\cdots :\chi_N(t_k)z_N].$$
Fix some $s\in \sigma$; then $z_s \ne 0$. Define the homomorphism
$$\rho \colon (\mathbb{C}^*)^\sigma \longrightarrow (\mathbb{C}^*)^{|\sigma|-1},\quad t \mapsto \Big{(} \frac{\chi_{i}(t)}{\chi_s(t)} \Big{)}_{i\in \sigma,\; i\ne s}.$$
Since the action of the torus $(\mathbb{C}^*)^\sigma$ on $W_\sigma$ is free, $\rho$ is injective. Since an injective homomorphism of algebraic groups is a closed embedding, $\rho$ is a homeomorphism onto its image. In particular, $\rho$ commutes with limits of sequences. By assumption, $t_k\cdot x$ tends to $y\in W_\sigma$ as $k\to \infty$. Hence, for the standard affine coordinates on the chart $U_s = \{z_s \ne 0\}$ we obtain 
$$\frac{\chi_i(t_k)z_i}{\chi_s(t_k)z_s} \longrightarrow \frac{y_i}{y_s} \quad \text{as}\quad k\to \infty.$$
For $i\in \sigma$ we have $z_i \ne 0$, and therefore
$$\frac{\chi_i(t_k)}{\chi_s(t_k)} \longrightarrow \frac{y_iz_s}{y_s z_i}\quad \text{as}\quad k\to \infty.$$
Thus, the sequences $\chi_i(t_k)/\chi_s(t_k)$ for $i\in \sigma$ converge in the torus $(\mathbb{C}^*)^{|\sigma|-1}$. Since $\rho$ is closed embedding, $t_k$ converges in $(\mathbb{C}^*)^\sigma$, which proves the claim.
\end{proof}

\begin{theorem}\label{homeomorphism}
There is a canonical homeomorphism
$$h_\sigma\colon W_\sigma/T^n \longrightarrow \mathring P_\sigma \times F_\sigma,\quad h_\sigma = (\widehat{\mu}_L, p_\sigma).$$
\end{theorem}
\begin{proof}
By the previous lemma, the action of $(\mathbb{C}^*)^\sigma$ on $W_\sigma$ is free and proper. Hence, there arises a principal $(\mathbb{C}^*)^\sigma$-bundle
$$(\mathbb{C}^*)^\sigma \longrightarrow W_\sigma \xlongrightarrow{\pi_\sigma} W_\sigma /(\mathbb{C}^*)^\sigma = F_\sigma.$$
Observe that $\pi_{\sigma}$ is $T^n$-invariant. Since the bundle is principal with respect to the group $(\mathbb{C}^*)^\sigma$, locally, say over an open set $U\subseteq F_\sigma$, there exists a $(\mathbb{C}^*)^\sigma$-equivariant homeomorphism $U\times (\mathbb{C}^*)^\sigma \xrightarrow{\sim} \pi^{-1}_\sigma(U)$, which gives rise to a homeomorphism $U \times (\mathbb{C}^*)^\sigma/T^n \xrightarrow{\sim} \pi^{-1}_\sigma(U)/T^n$. Thus, the quotient map $p_\sigma$ induced by $\pi_\sigma$ is a fiber bundle
$$(\mathbb{C}^*)^\sigma/T^n \longrightarrow W_\sigma/T^n \xlongrightarrow{p_\sigma} W_\sigma /(\mathbb{C}^*)^\sigma = F_\sigma.$$
From the convexity theorem it follows that $\widehat{\mu}_L$ homeomorphically maps each fiber of the fiber bundle $p_\sigma$ onto $\mathring P_\sigma$. Therefore, the fiber bundle $p_\sigma$ is trivial, and the trivialization is given by the map $h_\sigma$.
\end{proof}

\subsection{Chamber Decomposition of the Moment Polytope}

Above we obtained the stratification $W_\sigma$ of $X$. Although the strata are pairwise disjoint, the sets $\mathring P_\sigma$ may intersect. Following Goresky and MacPherson \cite{GoreskyMacPherson}, we define the chambers $C_\omega$ in the moment polytope $P$ as follows. Let $\omega$ be a collection of admissible sets, then $C_\omega$ is said to be \emph{a chamber} if and only if
\begin{equation}\label{chambers}
C_\omega = \bigcap_{\sigma \in \omega} \mathring P_\sigma \quad \text{such that}\quad C_\omega \ne \varnothing \quad \text{and}\quad C_\omega \cap \mathring P_\sigma = \varnothing \quad \text{for all}\quad \sigma\notin \omega.  
\end{equation}

By the convexity theorem, for each face of an admissible $P_{\sigma}$ is admissible. Therefore, 
$$
P = \bigsqcup_{\omega}C_{\omega}.
$$
We define the \emph{space of parameters $F_\omega$ of chamber $C_{\omega}$} as 
$$F_\omega := \bigsqcup_{\sigma \in \omega} F_\sigma,\quad \text{where the union is taken in}\; X/(\mathbb{C}^*)^n.$$
\begin{proposition}\label{chamberspaceofparameters}
For all $c\in C_\omega$ the space $F_\omega$ is homeomorphic to the GIT quotient $X /\!\!/_{L_{-c}}(\mathbb{C}^*)^n$.
\end{proposition}
\begin{proof}
By the definition of $F_{\sigma}$, we have $F_{\omega} = \bigsqcup_{\sigma \in \omega}W_{\sigma}/(\mathbb{C}^*)^n$. Using Proposition \ref{momentmapcriterion}, we conclude that $F_{\omega} = X^{ps}(L_{-c})/(\mathbb{C}^*)^n$ for an arbitrary $c \in C_{\omega}$. There is a canonical homeomorphism $X^{ps}(L_{-c})/(\mathbb{C}^*)^n \cong X /\!\!/_{L_{-c}}(\mathbb{C}^*)^n$, which takes each polystable orbit to its image under the map $q_{L_{-c}}$ in the GIT quotient.
\end{proof}
\begin{remark}
According to Theorem \ref{Kempf-Ness-Kirwan}, for all $c\in C_\omega$ there is a canonical homeomorphism $\widehat{\mu}^{-1}_{L}(c) \cong F_{\omega}$.
\end{remark}

\begin{proposition}\label{chamberhomeomorphism}
There is a canonical homeomorphism
$$h_\omega \colon \widehat{\mu}_L^{-1}(C_\omega)
\longrightarrow C_\omega \times F_\omega.$$
\end{proposition}
\begin{proof}
Define
$$
h_{\omega} := (\widehat{\mu}_L, p),
$$
where $p: X/T^n \to X/(\mathbb{C}^*)^n$ is the quotient map.
The map $h_{\omega}$ is continuous, since $\widehat{\mu}_L$ and $p$
are continuous. Observe that $p|_{W_\sigma/T^n}=p_\sigma$, and hence
$h_\omega$ and $h_\sigma$ agree on
$(W_\sigma/T^n)\cap\widehat{\mu}_L^{-1}(C_\omega)$.

Let $(c,z)\in C_\omega\times F_\omega$. Since the sets $F_\sigma$
for $\sigma\in\omega$ partition $F_\omega$, there exists a unique
$\sigma\in\omega$ such that $z\in F_\sigma$. Since
$C_\omega\subseteq\mathring P_\sigma$, the inverse of
$h_\omega$ is given by
$$
h^{-1}_{\omega}(c,z)=h^{-1}_{\sigma}(c,z).
$$
Thus, $h_\omega$ is a continuous bijection.

Let $K\subset C_\omega$ be compact. Since $K$ is closed in $P$,
$\widehat{\mu}_L^{-1}(K)$ is a closed subset of the compact space
$X/T^n$ and hence is compact. By Proposition
\ref{chamberspaceofparameters}, $F_\omega$ is metrizable. Therefore
the restriction
$$
h_\omega\big|_{\widehat{\mu}_L^{-1}(K)}
\colon \widehat{\mu}_L^{-1}(K)\longrightarrow K\times F_\omega
$$
is a continuous bijection from a compact space to a Hausdorff space,
and hence a homeomorphism. For any convergent sequence in
$C_\omega\times F_\omega$, its first coordinates together with their
limit form such a compact set $K$. Thus $h_\omega^{-1}$ is sequentially
continuous. Since $C_\omega\times F_\omega$ is metrizable,
$h_\omega^{-1}$ is continuous.
\end{proof}
\subsection{Dominant Morphisms from the Chow Quotient to the GIT Quotients}

Let $L$ be an arbitrary $G$-linearized ample line bundle over $X$. One of the key properties of the Chow quotient is the existence of a surjective algebraic morphism
\begin{equation}\label{dominantmorphism}
p_{L}\colon X/\!\!/_{Ch}G \longrightarrow X/\!\!/_{L}G,
\end{equation}
which will be constructed further as follows.

Let $C \in X/\!\!/_{Ch}G$ be an arbitrary algebraic cycle in the Chow quotient. By the definition of an algebraic cycle, there exist irreducible subvarieties $C_i$ in $X$ with multiplicities $m_i\ge 0$ such that $C=\sum_i m_i C_i$. From the definition of the Chow variety it follows that all the $C_i$ have the same dimension. Moreover, it follows from the definition of the Chow quotient that each $C_i = \overline{Gx_i}$ is the closure of some maximal-dimensional $G$-orbit $ Gx_i$ in $X$. We define the \emph{support of $C$} as 
$$\operatorname{supp}C := \bigcup_i C_i.$$

\begin{proposition}[\cite{HuTopological, BialynickiBirulaSommese}]\label{subdivision}
The image $\mu_L(\operatorname{supp}C)$ coincides with the moment polytope $P=\mu_L(X)$. Moreover, the convex polytopes $P_i=\mu_L(\overline{Gx_i})$ either coincide pairwise or intersect in a common proper face.
\end{proposition}

\begin{lemma}
If $X^{ss}(L)$ is nonempty, then the intersection $\operatorname{supp}C\cap X^{ss}(L)$ contains exactly one closed $G$-orbit in $X^{ss}(L)$.
\end{lemma}
\begin{proof}
By Proposition \ref{subdivision}, we can choose an orbit $O \subset \operatorname{supp}C$ such that $0 \in \mu_{L}(O)$. By Proposition \ref{momentmapcriterion}, the orbit $O$ is closed in the semistable locus $X^{ss}(L)$. Then the orbit $O$ lies in the intersection $\operatorname{supp}C \cap X^{ss}(L)$. Moreover, see \cite{HuTopological}, in the support of a single cycle in the Chow quotient, two distinct orbits cannot have the same moment image; hence the uniqueness of $O$ follows.
\end{proof}

Thus, we can well-define 
$$p_{L}(C) := q_{L}(\operatorname{supp}C \cap X^{ss}(L)),$$
where $q_L$ is the canonical GIT morphism.

We define the \emph{Chow family}
$$
    F_{Ch} := \{(x,C) \in X \times (X/\!\!/_{Ch}G) \; |\; x \in \operatorname{supp}C \}.
$$
In other words, $F_{Ch}$ is the family of supports of algebraic cycles parameterized by the points in the Chow quotient
$X/\!\!/_{Ch}G$. There are two canonical projections defined
$$
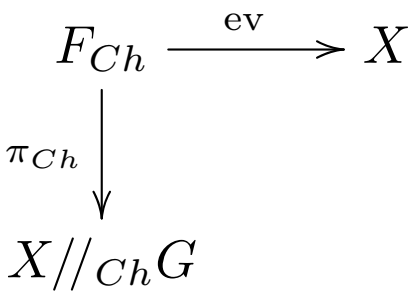
\xymatrix{
F_{Ch} \ar[r]^{\mathrm{ev}} \ar[d]_{\pi_{Ch}} & X \\
X/\!/_{Ch}G &
}
$$
Observe that $F_{Ch}$ is an algebraic subvariety in $X\times X/\!\!/_{Ch}G$ and $\operatorname{supp}C = \operatorname{ev}\big{(}\pi^{-1}_{Ch}(C) \big{)}$.

From Proposition \ref{momentmapcriterion} it follows that the set $W \subset X$ of points lying in generic $G$-orbits is contained in $X^{ss}(L)$. Moreover, the GIT morphism $q_L$ is $G$-invariant. Therefore, there is a well-defined morphism
$$\widehat{q}_L \colon W/G \longrightarrow X/\!/_{L}G,$$
making the following diagram commute
$$
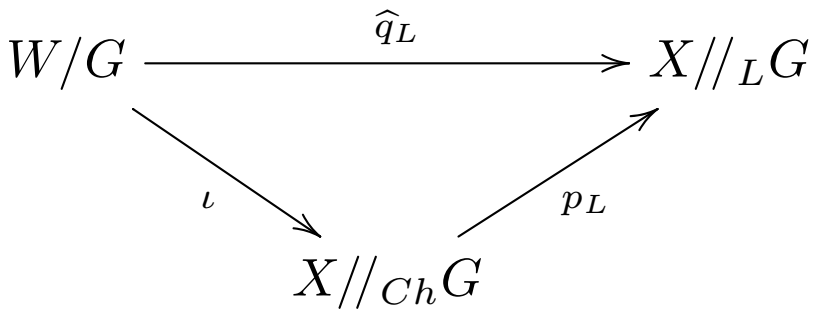
\xymatrix{
W /G \ar[rr]^{\widehat{q}_L} \ar[dr]_{\iota} && X/\!/_{L}G \\
& X/\!/_{Ch}G \ar[ur]_{p_L} &
}
$$
Moreover, if $0\in \mathring P$, then from Proposition \ref{momentmapcriterion} it follows that all $G$-orbits lying in $W$ are closed in $X^{ss}(L)$, and hence $\widehat{q}_L$ is an isomorphism onto its image, that is, $p_L$ is a birational morphism.

\subsection{Torus Actions on Grassmann Manifolds}


There are two standard torus actions on $G_{n,k} = G_k(\mathbb{C}^n)$: the action of the compact torus $T^n = (S^1)^n$ and the action of the algebraic torus $(\mathbb{C}^*)^n$. The $T^n$-action is the restriction of the $(\mathbb{C}^*)^n$-action. 

The manifold $G_{n,k}$ can be embedded in the projective space $\mathbb{C}P(\Lambda^k \mathbb{C}^n)$ via the \emph{Pl\"ucker embedding}. For a $k$-plane $Z=\operatorname{span}\{v_1,\ldots, v_k\}$ the Pl\"ucker embedding is defined by the following formula:
$$p(Z) = \operatorname{span}\{ v_1 \wedge \cdots \wedge v_k\} = \Lambda^k Z.$$
Let $e_1,\ldots, e_n$ be the standard basis in $\mathbb{C}^n$. Then we obtain homogeneous coordinates for $\mathbb{C}P(\Lambda^k \mathbb{C}^n) \cong \mathbb{C}P^{N_k}$, where $N_k = \binom{n}{k}-1$, corresponding to the basis vectors $e_{i_1}\wedge \cdots \wedge e_{i_k} \in \Lambda^k \mathbb{C}^n$ for $1\le i_1<\cdots <i_k \le n$. In this way the Pl\"ucker embedding
$$p\colon G_{n,k} \longhookrightarrow \mathbb{C}P^{N_k},\quad Z\mapsto [\cdots:P^{i_1,\ldots,i_k}(Z): \cdots] \quad \text{for}\quad 1\le i_1<\cdots < i_k \le n,$$
takes a $k$-plane $Z$ to its Pl\"ucker coordinates $P^{i_1,\ldots,i_k}(Z)$.

Consider the standard representation $\rho$ of the (compact or algebraic) torus on $\mathbb{C}^n$. The $k$-th exterior power $\Lambda^k \rho$ is a representation of the torus on the vector space $\Lambda^k \mathbb{C}^n$. Hence, $\Lambda^k \rho$ induces a torus action on $\mathbb{C}P(\Lambda^k \mathbb{C}^n) \cong \mathbb{C}P^{N_k}$:
$$(t_1,\ldots,t_n)\cdot [\cdots: z^{i_1,\ldots,i_k}:\cdots] = [\cdots: t_{i_1}\cdots t_{i_k} z^{i_1,\ldots,i_k} : \cdots].$$
Observe that under the standard torus action on $G_{n,k}$ and the torus action on $\mathbb{C}P^{N_k}$, the Pl\"ucker embedding $p$ is torus equivariant.

There is a tautological rank $k$ vector bundle $\mathcal{O}_{G_{n,k}}(-1)$ on $G_{n,k}$. Consider its dual bundle $\mathcal{O}_{G_{n,k}}(1)$. On the other hand, there is a tautological line bundle $\mathcal{O}(-1)$ on $\mathbb{C}P^{N_k}$ and its dual line bundle $\mathcal{O}(1)$.
\begin{proposition}
    There is an isomorphism of line bundles 
    $$p^* \mathcal{O}(1) \cong \Lambda^k \mathcal{O}_{G_{n,k}}(1).$$
\end{proposition}
\begin{proof}

    Indeed, let $Z$ be an arbitrary complex $k$-plane in $\mathbb{C}^n$. The fiber of $p^{*}\mathcal{O}(1)$ over $Z$ equals the fiber of $\mathcal{O}(1)$ over $p(Z) = \Lambda^k Z$, which is the linear space $(\Lambda^k Z)^*$. On the other hand, the fiber of $\Lambda^k \mathcal{O}_{G_{n,k}}(1)$ over $Z$ equals $\Lambda^k Z^*$. But we have a canonical isomorphism of the vector spaces $(\Lambda^k Z)^* \cong \Lambda^k Z^*$.
\end{proof}

Denote $L:= p^* \mathcal{O}(1)$. Note that $L$ is a very ample line bundle over $G_{n,k}$, which defines the Pl\"ucker embedding. More precisely, the vector space $V:=H^0(G_{n,k};L)$ of sections of the line bundle $L$ is finite-dimensional. The Pl\"ucker coordinates $P^{i_1,\ldots,i_k}$ form a basis of this space. The corresponding projective embedding $G_{n,k} \hookrightarrow \mathbb{C}P(V^*)$ is given by evaluation of these basis sections on points of $G_{n,k}$. This is precisely the Pl\"ucker embedding $p$.

The bundle $L$ can be $(\mathbb{C}^*)^n$-linearized in the standard way. Under this linearization, the moment map $\mu_{L}$ is given by the following formula:
\begin{equation}
\mu_L \colon G_{n,k} \longrightarrow \mathbb{R}^n,\quad \mu_L(Z)= \frac{\sum_{i_1,\ldots,i_k}\Lambda_{i_1,\ldots,i_k} |P^{i_1,\ldots,i_k}(Z)|^2}{\sum_{i_1,\ldots,i_k} |P^{i_1,\ldots,i_k}(Z)|^2},
\end{equation}
where $\Lambda_{i_1,\ldots,i_k}:= e_{i_1}+\ldots + e_{i_k} \in \mathbb{R}^n$ are the weights of the representation $\Lambda^k \rho$. The moment polytope $\operatorname{im} \mu_L=\Delta_{n,k}$ is known as \emph{the hypersimplex}. Observe that the vertices of $\Delta_{n,k}$ are $\Lambda_{i_1,\ldots,i_k}$. Therefore, Assumption \ref{assumption} holds for Grassmannians.


\section{Constructing the Model for the Orbit Space $X/T^n$}\label{main}

Let $X$ be a projective variety with an action of the algebraic torus $(\mathbb{C}^*)^n$. Let there be given an ample $(\mathbb{C}^*)^n$-linearization $L$ and a natural number $m$ such that $L^{\otimes m}$ is very ample. In other words, there is given an equivariant embedding $i\colon X \hookrightarrow \mathbb{C}P^N$, where the $(\mathbb{C}^*)^n$-action on $\mathbb{C}P^N$ is given by formula (\ref{actiononCPN}). With respect to the induced action of the compact torus $T^n$ on $X$, we choose the moment map $\mu_L = \frac{1}{m}\mu_{L^{\otimes m}}$, where $\mu_{L^{\otimes m}} \colon X \to \mathbb{R}^n$ is given by formula (\ref{momentmapformula}) via the weights $\alpha_0,\ldots, \alpha_N \in \mathbb{Z}^n$. Finally, it will be essential for us that Assumption \ref{assumption} holds, according to which the weights $\alpha_i$ are in one-to-one correspondence with the vertices $v_i$ of the moment polytope $P=\operatorname{im} \mu_L$, which are the moment images of the fixed points $p_i$.

For the moment polytope, we define the \emph{admissible polytopes} $P_\sigma$ as the convex hull of the set of vertices $v_i$ for $i\in \sigma$, where $\sigma$ is an \emph{admissible set} defined by (\ref{admissibleset}). For the space $X$, we introduce the torus-invariant \emph{stratification} $W_\sigma$ by (\ref{stratum}). Then we prove, see Theorem \ref{homeomorphism}, that there exists a canonical homeomorphism
$$h_\sigma \colon W_\sigma/T^n \xlongrightarrow{\sim} \mathring P_\sigma \times F_\sigma,$$
where $F_\sigma = W_\sigma / (\mathbb{C}^*)^n$ is the \emph{space of parameters of the stratum $W_\sigma$}.

The goal of this section is to construct a Buchstaber-Terzi\'c orbit space model, that is to construct a continuous projection
\begin{equation}
H \colon P\times X/\!\!/_{Ch}(\mathbb{C}^*)^n \longrightarrow X/T^n,
\end{equation}
such that:
\begin{enumerate}
\item[(i)] $\widehat{\mu}_L \circ H = \operatorname{pr}_1$, where $\widehat{\mu}_L \colon X/T^n \to P$ is the map induced by $\mu_L$ and $\operatorname{pr}_1 \colon P\times X/\!\!/_{Ch}(\mathbb{C}^*)^n \to P$ is the projection onto the first factor.
\item[(ii)] For a space $\widetilde F_\sigma$ defined by 
$$H^{-1}(W_\sigma/T^n) = \mathring P_\sigma \times \widetilde F_\sigma,$$
there exists a projection 
$$q_\sigma \colon \widetilde F_\sigma \longrightarrow F_\sigma,$$
such that the composition
$$\mathring P_\sigma \times \widetilde F_\sigma \xrightarrow{H} W_\sigma/T^n  \xrightarrow{h_\sigma} \mathring P_\sigma \times F_\sigma$$
coincides with
$$\mathring P_\sigma \times \widetilde F_\sigma \xrightarrow{(\operatorname{id}, q_\sigma)} \mathring P_\sigma \times F_\sigma.$$
\end{enumerate}
If such a projection $H$ exists, then the spaces $\widetilde F_\sigma$ are called the \emph{virtual spaces of parameters}, and the Chow quotient $$\mathcal{F}=X/\!\!/_{Ch}(\mathbb{C}^*)^n$$ is called a \emph{universal space of parameters} for the orbit space $X/T^n$.

To construct the projection $H$, we use the following method. First, we decompose the moment polytope $P$ into \emph{chambers} $C_\omega$, see formula (\ref{chambers}), where $\omega$ is a certain collection of admissible sets $\sigma$. Second, for each chamber $C_\omega$ we define the \emph{space of parameters $F_\omega$ of the chamber $C_\omega$} as the orbit space
$$F_\omega := \bigsqcup_{\sigma \in \omega} F_\sigma.$$
In Proposition \ref{chamberspaceofparameters} we show that for all $c\in C_\omega$ there exists a homeomorphism from $F_\omega$ to the GIT quotient $X/\!\!/_{L_{-c}}(\mathbb{C}^*)^n$. In Proposition \ref{chamberhomeomorphism}, using the homeomorphisms $h_\sigma$, we prove that for each chamber $C_\omega$ there exists a canonical homeomorphism
$$h_\omega \colon \widehat{\mu}^{-1}_L(C_\omega) \xlongrightarrow{\sim} C_\omega \times F_\omega.$$
Third, for each chamber $C_\omega$, using the algebraic morphism (\ref{dominantmorphism}) from the Chow quotient $X/\!\!/_{Ch}(\mathbb{C}^*)^n$ to an arbitrary GIT quotient $X/\!\!/_{L_{-c}}(\mathbb{C}^*)^n$ for $c\in C_\omega$ and the homeomorphism from this GIT quotient to $F_\omega$, we define a continuous map
\begin{equation}
p_\omega \colon \mathcal{F} \longrightarrow F_\omega,
\end{equation}
which takes an arbitrary algebraic cycle $Z\in X/\!\!/_{Ch}(\mathbb{C}^*)^n$ to the orbit space of the unique polystable orbit $(\mathbb{C}^*)^nx \subset Z$ under the $(\mathbb{C}^*)^n$-action. 
First, we define $H$ locally,
\begin{equation}
H|_{C_{\omega} \times \mathcal{F}}(x,Z) := h^{-1}_{\omega}\big(x,p_\omega(Z) \big) \in \widehat{\mu}^{-1}_L(C_\omega) \subset X/T^n.
\end{equation}
Finally, we define the map $H$ globally as a union of maps:
\begin{equation}\label{mainmap}
H\colon P\times \mathcal{F}= \bigsqcup_{\omega} C_\omega \times \mathcal{F} \xlongrightarrow{\sqcup_{\omega}(\operatorname{id},p_\omega)} \bigsqcup_{\omega} C_\omega \times F_\omega \xlongrightarrow{\sqcup_\omega h^{-1}_{\omega}} \bigsqcup_{\omega} \widehat{\mu}^{-1}_L(C_\omega) = X/T^n,
\end{equation}
where the topology on the middle term is given by the topology induced by the continuous bijective map
$$h\colon X/T^n \longrightarrow \bigsqcup_{\omega} C_\omega \times F_{\omega} \subset P\times X/(\mathbb{C}^*)^n,\quad h=(\widehat{\mu}_L,p),$$
where $p\colon X/T^n \to X/(\mathbb{C}^*)^n$ is the quotient map,
that is, a subset $U\subseteq\bigsqcup_{\omega} C_\omega \times F_{\omega}$ is open if and only if $U=h(V)$ for some open $V\subseteq X/T^n$. We will call this topology the \emph{$h$-topology}. Observe that under the $h$-topology, the map $h$ is a homeomorphism and $h^{-1}=\sqcup_{\omega}h^{-1}_{\omega}$. It is also useful to note that the $h$-topology is, in general, finer than the subspace topology induced from the product $P\times X/(\mathbb{C}^*)^n$. Moreover, unlike the subspace topology, the $h$-topology is Hausdorff.
\begin{theorem}\label{ourmainTh}
The map $H \colon P\times \mathcal{F} \to X/T^n$ is a continuous surjection, and the orbit space $X/T^n$ is homeomorphic to the quotient space $(P\times \mathcal{F})/_\sim$, where $\sim$ is the equivalence relation given by the map $H$.  
\end{theorem}

The proof of the theorem follows immediately from the following lemma.

\begin{lemma}
The map
$$\bigsqcup_{\omega}(\operatorname{id},p_\omega)\colon\bigsqcup_{\omega} C_\omega \times \mathcal{F} \longrightarrow \bigsqcup_{\omega} C_\omega \times F_\omega$$
is continuous, where the topology on the right-hand side is the $h$-topology.
\end{lemma}
\begin{proof}
Consider a sequence $(x_m,Z_m)\in C_{\omega_m} \times \mathcal{F}$ that converges as $m\to \infty$ to a point $(x,Z)\in C_{\omega} \times \mathcal{F}$. We will show that
$$\big(x_m, p_{\omega_m}(Z_m)\big) \xlongrightarrow[m\to \infty]{} \big(x,p_{\omega}(Z)\big).$$
By the Urysohn Subsequence Principle, in any topological space a sequence $a_m$ converges to $a$ if and only if for every subsequence $a_{m_k}$ there exists a further subsequence $a_{m_{k_{\ell}}}$ such that $a_{m_{k_{\ell}}} \to a$ as $\ell \to \infty$. Since the space $X/T^n$ is compact, the space $\bigsqcup_{\omega} C_{\omega} \times F_{\omega}$ is also compact under the $h$-topology. Therefore, we may assume that $\big(x_m, p_{\omega_m}(Z_m)\big)$ converges as $m\to \infty$. Observe that the projection map $\operatorname{pr}_1\colon \bigsqcup_{\omega}C_{\omega} \times F_{\omega} \to P$ onto the first factor is continuous under the $h$-topology, since the following diagram commutes
$$
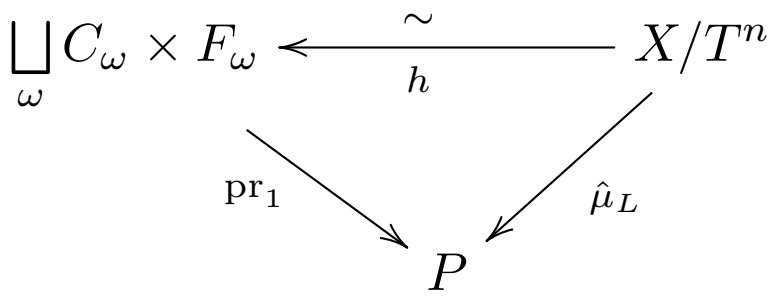
\xymatrix{
    \bigsqcup\limits_{\omega} C_{\omega} \times F_{\omega} \ar[dr]_{\operatorname{pr}_1} & & X/T^n \ar[ll]_{\sim}^{h} \ar[dl]^{\hat{\mu}_L} \\
    & P &
}
$$
Therefore, $\operatorname{pr}_1 \big(x_m, p_{\omega_m}(Z_m)\big) \to x$ as $m\to \infty$. Let
$$\big(x_m, p_{\omega_m}(Z_m)\big) \xlongrightarrow[m\to \infty]{} (x,p)\quad \text{for}\quad p\in X/(\mathbb{C}^*)^n.$$
Let 
$$y_m:= h^{-1}\big(x_m, p_{\omega_m}(Z_m)\big),\quad y:= h^{-1}(x,p)\in X/T^n.$$
We have a convergent sequence 
$$y_m \xlongrightarrow[m\to \infty]{} y.$$
Since the $T^n$-orbit $y_m$ is contained in the $(\mathbb{C}^*)^n$-orbit $p(y_m)$, and $p(y_m) = p_{\omega_m}(Z_m)$, and the $(\mathbb{C}^*)^n$-orbit $p_{\omega_m}(Z_m)$ is contained in $\operatorname{supp} Z_m$, we have $$y_m\subset \operatorname{supp}Z_m.$$
Consider the Chow family $F_{Ch} \subset X\times \mathcal{F}$ together with the $T^n$-action, which on the first factor coincides with the $T^n$-action on $X$ and is trivial on the second factor. Then there is $F_{Ch}/T^n$, and $(y_0,Z_0) \in F_{Ch}/T^n$ if and only if $y_0 \subseteq \operatorname{supp} Z_0$. Thus, $(y_m,Z_m) \in F_{Ch}/T^n$ for all $m\in \mathbb{N}$. Since $F_{Ch}/T^n$ is a closed subset in the product $X/T^n \times \mathcal{F}$, we have $(y_m,Z_m)\to(y,Z) \in F_{Ch}/T^n$ as $m\to \infty$, that is,
$$y \subset \operatorname{supp}Z.$$
The $T^n$-orbit $y$ is contained in the $(\mathbb{C}^*)^n$-orbit $p=p(y)$ and is contained in the $(\mathbb{C}^*)^n$-invariant set $\operatorname{supp} Z$; hence $p\subseteq \operatorname{supp}Z$. Since $\widehat{\mu}_{L}(y) = x$, we get $p \subset X^{ps}(L_{-x})$. Since the intersection $\operatorname{supp} Z \cap X^{ps}(L_{-x})$ contains a unique polystable orbit $p_{\omega}(Z)$, we have $p_{\omega}(Z) = p$.
\end{proof}

From the explicit form (\ref{mainmap}) of the projection $H$ and its continuity, we obtain 
\begin{theorem}
The virtual space of parameters $\widetilde F_\sigma$ admits a canonical structure of an algebraic variety and can be described as follows:
\begin{equation}\label{virtualspace}
\widetilde{F}_\sigma := \operatorname{pr}_2\big(H^{-1}(W_\sigma/T^n) \big) = \{ Z\in \mathcal{F}\; |\; \operatorname{supp} Z\cap W_\sigma \ne \varnothing \}, 
\end{equation}
and for the structural algebraic projections $q_\sigma \colon \widetilde F_\sigma \to F_\sigma$ well-defined by
\begin{equation}\label{virtualprojection}
q_\sigma := p_{\omega}|_{\widetilde{F}_{\sigma}}\quad \text{for any}\;\; \omega\;\; \text{such that}\;\; \sigma\in \omega,
\end{equation}
the composition $\mathring P_\sigma \times \widetilde F_\sigma \xrightarrow{H} W_\sigma/T^n \xrightarrow{h_\sigma} \mathring P_\sigma \times F_\sigma$ coincides with $\mathring P_\sigma \times \widetilde F_\sigma \xrightarrow{(\operatorname{id},q_\sigma)} \mathring P_\sigma \times F_\sigma$.    
\end{theorem}

We are ready to state the main theorem of this section.

\begin{theorem}\label{ourbigtheorem}
As the structural data of the Buchstaber--Terzi\'c orbit space model for $X/T^n$, one can take
\begin{itemize}
\item the moment map $\mu_L \colon X \to P$;
\item the stratification $W_\sigma$ given by (\ref{stratum});
\item the polytopes $P_\sigma = \overline{\mu_L(W_\sigma)}$;
\item the spaces of parameters $F_\sigma = W_\sigma/(\mathbb{C}^*)^n$;
\item the canonical homeomorphisms $h_\sigma \colon W_\sigma/T^n \xrightarrow{\sim} \mathring P_\sigma \times F_\sigma$, $h_\sigma = (\widehat{\mu}_L,p_\sigma)$, where $p_\sigma \colon W_\sigma/T^n \to F_\sigma$ is the quotient map, see Theorem \ref{homeomorphism};
\item the universal space of parameters $\mathcal{F}=X/\!\!/_{Ch}(\mathbb{C}^*)^n$;
\item the virtual spaces of parameters $\widetilde{F}_\sigma := \{ Z\in \mathcal{F}\; |\; \operatorname{supp} Z\cap W_\sigma \ne \varnothing \}$ together with the structural projections $q_\sigma \colon \widetilde F_\sigma \to F_\sigma$, $q_\sigma := p_{\omega}|_{\widetilde{F}_{\sigma}}$.
\end{itemize}
\end{theorem}

In the case of the standard action of $T^n$ on $X=G_{n,2}$, in \cite{BT3} Buchstaber and Terzi\'c constructed the projection
$$H_n \colon \Delta_{n,2}\times \mathcal{F}_n \longrightarrow G_{n,2}/T^n,$$
where the universal space of parameters $\mathcal{F}_n$ is realized as the De Concini--Procesi wonderful compactification \cite{DeConciniProcesi} of $\overline{F}_n$, where $\overline{F}_n$ is the closure of the space of parameters $F_n$ of the main stratum in $(\mathbb{C}P^1)^N$. In \cite{BT5} it is proved that $\mathcal{F}_n$ is diffeomorphic to the Deligne--Mumford compactification $\overline{\mathcal{M}}_{0,n}$ of rational curves with $n$ marked points. Using Kapranov's isomorphism \cite{Kapranov} between $G_{n,2}/\!\!/_{Ch}(\mathbb{C}^*)^n$ and $\overline{\mathcal{M}}_{0,n}$, in \cite{BT5}, Section 5.2, Buchstaber and Terzi\'c interpreted the construction of the projection $H_n$ by realizing $\mathcal{F}_n$ as $G_{n,2}/\!\!/_{Ch}(\mathbb{C}^*)^n$, which immediately implies that the structural data considered by Buchstaber and Terzi\'c coincide with the data from Theorem \ref{ourbigtheorem}.


\section{Subtorus Actions on Toric Varieties}\label{Subtorisection}

\subsection{Secondary Fan and Secondary Polytope}

The idea of the secondary fan $S_{\operatorname{fan}}(A)$ and the secondary polytope $S_{\operatorname{poly}}(A)$ of an $A$-configuration of vectors in a vector space $\mathbb{R}^k$ belongs to Gelfand, Kapranov, and Zelevinsky, see \cite{GelfandZelevinskyKapranovHyp, GelfandZelevinskyKapranovDokl}. We follow the book \cite{GelfandKapranovZelevinsky} for the definitions.

Let $A \subset \mathbb{R}^k$ be a finite configuration of vectors and let $Q\subset \mathbb{R}^k$ be the convex polytope equal to the convex hull of $A$. We assume that $\operatorname{aff}A = \mathbb{R}^k$; then $\dim Q = k$. By a \emph{polytopal subdivision of the pair $(Q,A)$} we mean a set of pairs $(Q_i,A_i)$, where polytopes $Q_i$ form a subdivision of the polytope $Q$ and $Q_i$ is a convex hull of $A_i \subseteq A$. Consider the vector space $\mathbb{R}^A$ consisting of heights $\omega\colon A \to \mathbb{R}$, $a\mapsto \omega_a$. For fixed heights $\omega \in \mathbb{R}^{A}$, consider a set $\Xi_\omega$ of the affine functions
$$\xi\colon \mathbb{R}^k\longrightarrow \mathbb{R},\quad \xi(x_1,\ldots, x_k) = \xi_0 + \xi_1 x_1 + \ldots + \xi_k x_k,\quad \text{such that}\quad \xi(a)\ge \omega_a \;\; \text{for all}\;\; a\in A.$$
Using the set $\Xi_\omega$, we define the function
$$g_\omega \colon Q \longrightarrow \mathbb{R},\quad g_\omega(x) = \min_{\xi \in \Xi_\omega}(\xi(x)).$$
It is easy to see that $g_\omega$ is a concave PL-function. Moreover, the graph $\Gamma_{g_\omega} \subset Q\times \mathbb{R}$ is the upper boundary of the convex hull of the set of points $(a,\omega_a)\in \mathbb{R}^k\times \mathbb{R}$. By definition, the \emph{coherent polytopal subdivision $S(\omega)$ of the pair $(Q,A)$} is the set of pairs $(Q_i,A_i)$, where each polytope $Q_i$ is the image of a face $P_i \subseteq \Gamma_{g_\omega}$ under the vertical projection $\mathbb{R}^k\times \mathbb{R} \to \mathbb{R}^k$, and for all $a\in A_i$ we have $(a,\omega_a)\in P_i$.

By definition, the \emph{secondary fan} $S_{\operatorname{fan}}(A)$ consists of the \emph{secondary cones} $C(\omega)\subset \mathbb{R}^A$, where
$$C(\omega) := \{ \omega' \in \mathbb{R}^A\; |\; S(\omega) \text{ is a refinement of } S(\omega') \}.$$

For each triangulation $T$ of the pair $(Q,A)$, i.e., a polytopal subdivision such that each component $(Q_i,A_i)$ is a simplex and all $a\in A_i$ appear as the vertices of $Q_i$, and for an arbitrary $\omega \in \mathbb{R}^A$, we define the function
$$g_{T,\omega}\colon Q \longrightarrow \mathbb{R}$$
as the unique PL-function which is affine on each simplex of $T$ and satisfies $g_{T,\omega}(a) = \omega_a$ for all $a\in A$. To each triangulation $T$ there corresponds a linear function $L_T\in (\mathbb{R}^A)^*$ such that:
$$L_T \colon \mathbb{R}^A \longrightarrow \mathbb{R},\quad L_T(\omega) := \int_{Q} g_{T,\omega}(x)\,dx.$$
Finally, we define the \emph{secondary polytope} $S_{\operatorname{poly}}(A)$ as the convex hull of all linear functions $L_T\in (\mathbb{R}^A)^*$ for all $T$.

Directly from the definitions above one can prove
\begin{theorem}[\cite{GelfandKapranovZelevinsky}]\label{GKZcoherent}
The secondary fan $S_{\operatorname{fan}}(A)$ is the normal fan of the secondary polytope $S_{\operatorname{poly}}(A)$, and there is a one-to-one correspondence between the set of vertices of $S_{\operatorname{poly}}(A)$ and the set of all coherent triangulations of the pair $(Q,A)$.
\end{theorem}

\subsection{Quotient Fan and Fiber Polytope}

Starting from this point, we fix the following data:
\begin{itemize}
\item a dense algebraic torus $(\mathbb{C}^*)^n$ in the nonsingular projective toric variety $X$ with moment polytope $P$;
\item lattices $M,N$ of one-parameter subgroups and characters of $(\mathbb{C}^*)^n$, respectively, together with their realifications $M_{\mathbb{R}}, N_{\mathbb{R}}$ and the canonical pairing $M\otimes_{\mathbb{Z}} N \to \mathbb{Z}$;
\item an algebraic subtorus $H\cong (\mathbb{C}^*)^k$ of the algebraic torus $(\mathbb{C}^*)^n$.
\end{itemize}

In the context of subtorus actions on toric varieties in \cite{KapranovSZ}, the notion of a \emph{quotient fan} was introduced as follows. Let $\Sigma$ be a fan in $\mathbb{R}^n$ and let $L_{\mathbb{R}}\subseteq \mathbb{R}^n$ be a $k$-dimensional vector subspace of $\mathbb{R}^n$. By definition, the \emph{quotient fan} $\Sigma/L_{\mathbb{R}}$ is the common refinement of the images of the cones of $\Sigma$ under the linear projection along $L_{\mathbb{R}}$. Consider $\Sigma_X$ as the normal fan of $P$ for the projective toric variety $X\subseteq \mathbb{C}P^N$ with dense torus $(\mathbb{C}^*)^n$, and take a subtorus $H\cong (\mathbb{C}^*)^k$. This subtorus gives rise to a sublattice $L$ in $M$ and hence a rational vector subspace $L_{\mathbb{R}}$ in $M_{\mathbb{R}}$. Consider the algebraic torus $\mathbb{C}_H^*=(\mathbb{C}^*)^n/H$; it has the lattice of one-parameter subgroups $M(\mathbb{C}^*_H) \cong M/L$ and the lattice of characters $N(\mathbb{C}_H^*) \cong L^{\perp}$. Then $\Sigma_{X}/L_{\mathbb{R}}$ is a rational polyhedral fan in $M(\mathbb{C}_H^*) \otimes_{\mathbb{Z}} \mathbb{R} \cong M_{\mathbb{R}}/L_{\mathbb{R}}$.
\begin{proposition}[\cite{KapranovSZ}]   
The Chow quotient $X/\!\!/_{Ch}H$ is a not necessarily normal toric variety with dense algebraic torus $\mathbb{C}^*_H$. Moreover, the fan $\Sigma_{X/\!\!/_{Ch}H}$ coincides with the quotient fan $\Sigma_X/L_{\mathbb{R}}$.
\end{proposition}

The embedding $H\hookrightarrow (\mathbb{C}^*)^n$ induces a linear projection $\widetilde\pi\colon N_{\mathbb{R}} \rightarrow L^*_{\mathbb{R}}$ and the surjective restriction $\pi \colon P \to Q$, where $Q$ is the moment polytope of $X$ under the $H$-action. Consider the family $\{\pi^{-1}(q)\}_{q \in Q}$ of the fibers of $\pi$. Each fiber $\pi^{-1}(q)\subseteq \widetilde \pi^{-1}(q) \cong N_{\mathbb{R}}/L^*_{\mathbb{R}} \cong L^{\perp}_{\mathbb{R}}$ is a convex polytope $P_{q}$ in $L^{\perp}_{\mathbb{R}}$. Denote by $\Sigma_q \subseteq (L^{\perp}_{\mathbb{R}})^*\cong M_{\mathbb{R}}/L_{\mathbb{R}}$ the normal fan of $P_q$ for $q\in Q$. Let us define a fan $\Sigma_{\pi}$ as the common refinement of the fans $\Sigma_{q}$ for all $q\in Q$.

\begin{proposition}[\cite{KapranovSZ}]\label{KSZ}
The following statements hold:
\begin{itemize}
\item The toric variety $X_{\Sigma_{q}}$ is isomorphic to the GIT quotient $X /\!\!/_{L_{-q}}H$.
\item The fan $\Sigma_{\pi}$ coincides with the quotient fan $\Sigma_X/L_{\mathbb{R}}$.
\item The normalization $(X/\!\!/_{Ch}H)^{\nu}$ is the toric variety $X_{\Sigma_X/L_{\mathbb{R}}} = X_{\Sigma_{\pi}}$ with dense torus $\mathbb{C}^*_H$.
\item For all $q \in Q$ there is a canonical surjective toric morphism $p^\nu_{L_{-q}}\colon (X/\!\!/_{Ch}H)^{\nu} \rightarrow X /\!\!/_{L_{-q}}H$ induced by the morphism of fans $\Sigma_{\pi} \rightarrow \Sigma_{q}$.
\end{itemize}
\end{proposition}

The notion of a \emph{fiber polytope} $P_\pi$ was introduced in \cite{BilleraSturmfels} as a generalization of the notion of a secondary polytope, as the Minkowski integral
$$\int_{Q}\pi^{-1}(x)\,dx := \Big\{\frac{1}{\operatorname{vol}(Q)}\int_{Q} s(x)\,dx \;\Big|\; s\colon Q \to P \text{ is a section of }\pi \Big\}.$$

\begin{proposition}[\cite{KapranovSZ}]
The fan $\Sigma_{\pi}$ is the normal fan of the fiber polytope $P_{\pi}$.
\end{proposition}
\begin{corollary}
The normalization $(X/\!\!/_{Ch}H)^{\nu}$ of the Chow quotient is a projective toric variety over the fiber polytope $P_{\pi}$.
\end{corollary}

Now we consider the following important case. Take $X=\mathbb{C}P^n$ with the standard dense torus $(\mathbb{C}^*)^n$ realized as the intersection of all affine charts $U_i = \{z_i \ne 0\}$, and a subtorus $H\cong (\mathbb{C}^*)^k$, defined as the image of the map
$$(\mathbb{C}^*)^k \longhookrightarrow (\mathbb{C}^*)^n,\quad (t_1,\ldots, t_k)\mapsto [t_1^{a^1_0}\cdots t_k^{a^k_0}:\cdots: t_1^{a^1_n}\cdots t_k^{a^k_n}],$$
where $A=\{a_0,\ldots,a_n\} \subset \mathbb{Z}^k$ and $a_i = (a^1_i,\ldots,a^k_i)$ for all $i=0,\ldots,n$. To each $\omega = (\omega_a)_{a\in A} \in \mathbb{Z}^A$ we assign the one-parameter subgroup $p(\omega)$ of the dense torus $(\mathbb{C}^*)^n$ in $\mathbb{C}P^n$ defined by the formula
$$t\cdot [z_0:\cdots:z_n] = [t^{\omega_{a_0}}z_0:\cdots: t^{\omega_{a_n}}z_n],\quad t\in \mathbb{C}^*.$$
Therefore, there is a canonical linear projection
$$p\colon \mathbb{R}^A \longrightarrow M_{\mathbb{R}}$$
with kernel $\mathbb{R}\mathbf{1}=\mathbb{R}(1,\ldots,1)$. Thus, $M_{\mathbb{R}}\cong \mathbb{R}^A/\mathbb{R}\mathbf{1}$ and $N_{\mathbb{R}}\cong (\mathbb{R}^A)^*/\mathbb{R}\mathbf{1}^* \cong \mathbb{R}\mathbf{1}^{\perp}$. It turns out that
$$S_{\operatorname{fan}}(A)/p^{-1}(L_{\mathbb{R}}) = \Sigma_{\pi}\quad \text{and}\quad \frac{1}{\operatorname{vol}(Q)}S_{\operatorname{poly}}(A) = P_{\pi}.$$

\subsection{Toric Morphisms and Virtual Spaces of Parameters}

Consider the weights $\alpha_0,\ldots, \alpha_N \in \mathbb{Z}^k$ of the action of the algebraic torus $(\mathbb{C}^*)^k$ on the projective toric variety $X \subseteq \mathbb{C}P^N$ with dense torus $(\mathbb{C}^*)^n$. Assume that they are in general position, that is, Assumption \ref{assumption} holds. For the $(\mathbb{C}^*)^k$-action on $X$, there arises a moment map $\mu \colon X\to \mathbb{R}^k$, whose image is a convex polytope $Q=\operatorname{conv}\{ \alpha_0,\ldots, \alpha_N\}$. According to Theorem \ref{ourbigtheorem}, we can consider the Buchstaber--Terzi\'c model
$$H\colon Q\times \mathcal{F} \longrightarrow X/T^k,$$
where $\mathcal{F} = X/\!\!/_{Ch}(\mathbb{C}^*)^k$ is the universal space of parameters. Using the canonical normalization morphism
$$\nu \colon \mathcal{F}^{\nu} \longrightarrow \mathcal{F},$$
we can consider
\begin{equation}
H^{\nu} \colon Q\times \mathcal{F}^{\nu} \xrightarrow{(\operatorname{id}, \nu)} Q\times \mathcal{F} \xrightarrow{H} X/T^k.
\end{equation}
For this model of the orbit space $X/T^k$, there arise the virtual spaces of parameters
\begin{equation}
\widetilde F^{\nu}_\sigma := \operatorname{pr}_2\big( (H^{\nu})^{-1}(W_\sigma/T^k) \big)
\end{equation}
together with the maps
$$
q^{\nu}_\sigma\colon \widetilde F^{\nu}_\sigma \longrightarrow F_\sigma,
$$
defined by
\begin{equation}
q^{\nu}_\sigma := p^{\nu}_{\omega}|_{\widetilde{F}^{\nu}_{\sigma}}\quad \text{for any}\;\; \omega\;\; \text{such that}\;\; \sigma\in \omega,
\end{equation}
where 
\begin{equation}
p^{\nu}_\omega \colon \mathcal{F}^{\nu} \longrightarrow F_{\omega},\quad p^{\nu}_{\omega} := p_{\omega}\circ\nu.
\end{equation}
One can see that $p^{\nu}_{\omega} = p^{\nu}_{L_{-q}}$ for all $q\in C_{\omega}$. According to Proposition \ref{KSZ}, the map $p^{\nu}_{\omega}$ is a toric morphism induced by the morphism of fans $\widehat{p}^{\nu}_\omega\colon\Sigma_{\pi} \to \Sigma_{\omega}$, where $\Sigma_{\omega} = \Sigma_{q}$ for all $q\in C_{\omega}$.

\begin{proposition}
The space of parameters $F_{\sigma}$ admits an embedding into the GIT quotient $X/\!\!/_{L_{-q}}(\mathbb{C}^*)^k\cong F_{\omega}$, $q\in C_{\omega} \subset \mathring P_{\sigma}$, as a toric orbit of the torus $\mathbb{C}_H^{*}$-action on $F_{\omega}$, where $\mathbb{C}_H^{*} = (\mathbb{C}^*) ^ n / (\mathbb{C}^*)^k$. 
\end{proposition}
\begin{proof}
According to Proposition \ref{stratumXCPN}, for the action of the algebraic torus with weights in general position on the projective variety $X\subseteq \mathbb{C}P^N$, each stratum $W_\sigma$ coincides with the intersection of $X$ with the stratum
$$\widetilde W_\sigma = \{ [z_0:\ldots:z_N]\in \mathbb{C}P^N\; |\; z_{i}\ne 0 \Leftrightarrow i \in \sigma\}.$$
It follows that the actions of the tori $(\mathbb{C}^*)^n$ and $(\mathbb{C}^*)^k$ on $X$ give the same strata $W_\sigma$. Since $X$ is a toric variety with dense torus $(\mathbb{C}^*)^n$, each stratum $W_\sigma$ is a $(\mathbb{C}^*)^n$-orbit. By the definition of the space of parameters, $F_\sigma$ is the orbit space $W_{\sigma}/(\mathbb{C}^*)^k$. Since $X^{ps}(L_{-q})$ contains $W_\sigma$, there is an embedding $F_\sigma \hookrightarrow F_{\omega}$. Since $W_\sigma$ is a $(\mathbb{C}^*)^n$-orbit, $F_\sigma$ is a $\mathbb{C}^*_H$-orbit in $F_\omega$.
\end{proof}
Since $q^{\nu}_{\sigma} \colon \widetilde F^{\nu}_\sigma \to F_\sigma$ is a surjective map, we have
$$\widetilde F^{\nu}_\sigma = (q^{\nu})^{-1}_{\sigma}(F_\sigma) = (p^{\nu})^{-1}_{\omega}(F_\sigma).$$
In other words, the virtual space of parameters $\widetilde F^{\nu}_\sigma$ is obtained by taking the preimage of the $\mathbb{C}^*_H$-orbit $F_\sigma$ in $F_\omega$ under the toric morphism $p^{\nu}_{\omega}$. Moreover, the embedding $F_\sigma \hookrightarrow F_{\omega}$ as a $\mathbb{C}^*_H$-orbit gives rise to a cone $\tau_\sigma$ in the fan $\Sigma_{\omega}$. Denote by $\Sigma_\pi(\tau_\sigma)$ the set of cones $\tau\in \Sigma_\pi$ such that $\widehat{p}^{\nu}_\omega(\tau) = \operatorname{relint}(\tau_\sigma)$. Using the proposition 2.1.4 in \cite{HuLiuYau}, we can describe the fibers of $p^{\nu}_{\omega}$ over $\mathbb{C}^*_H$-orbit $F_\sigma$. We obtain the following result.

\begin{theorem}
There exist not necessarily irreducible algebraic varieties $Y_\sigma$ such that
\begin{itemize}
\item there exist algebraic isomorphisms $\phi_\sigma \colon \widetilde F^{\nu}_\sigma \xrightarrow{\sim} F_\sigma \times Y_\sigma$ such that the following diagram commutes
$$
\xymatrix{
\widetilde F^{\nu}_{\sigma} \ar[rr]_{\sim}^{\phi_\sigma} \ar[dr]_{q^{\nu}_\sigma} & & F_\sigma \times Y_\sigma \ar[dl]^{\operatorname{pr}_1} \\
& F_\sigma &
}
$$
\item there is a homeomorphism
$$
Y_{\sigma}\cong
\operatorname*{colim}_{\gamma \in \Sigma_{\pi}(\tau_\sigma)}
X_{\operatorname*{Star}_{\tau_{\sigma}}(\gamma)},
$$
where $X_{\operatorname{Star}_{\tau_{\sigma}}(\gamma)}$ is the toric variety constructed from the relative star $\operatorname{Star}_{\tau_{\sigma}}(\gamma)$ centered at the cone $\gamma$.
\end{itemize}
\end{theorem}

\subsection{Torus Actions of Complexity Two on the Complex Projective Space}

Using the Buchstaber--Terzi\'c model, we demonstrate a description of the homotopy type of the orbit spaces $\mathbb{C}P^{n}/T^{n-2}$ of linear complexity two toric actions on the projective space $\mathbb{C}P^n$ with a simplicial moment polytope $Q$. 

Let there be given an effective action of the algebraic torus $(\mathbb{C}^*)^{n-2}$ on the projective space $\mathbb{C}P^n$ with weight set $A=\{\alpha_0,\ldots, \alpha_n\} \subset \mathbb{Z}^{n-2}$ in general position.

\begin{proposition}
The Chow quotient $\mathbb{C}P^n/\!\!/_{Ch}(\mathbb{C}^*)^{n-2}$ is a normal variety, that is, $(\mathbb{C}P^n/\!\!/_{Ch}(\mathbb{C}^*)^{n-2})^{\nu} = \mathbb{C}P^n/\!\!/_{Ch}(\mathbb{C}^*)^{n-2}$.
\end{proposition}
\begin{proof}
The fan $\Sigma_{\pi}$ of the Chow quotient $\mathbb{C}P^n/\!\!/_{Ch}(\mathbb{C}^*)^{n-2}$ is two-dimensional and is the common refinement of the two-dimensional fans $\Sigma_q$ corresponding to the GIT quotients $\mathbb{C}P^n/\!\!/_{L_{-q}}(\mathbb{C}^*)^{n-2}$. For each $\gamma \subset \Sigma_{\pi}$ there exists a codimension-two face of the simplex $\Delta^n$ such that the section of the two-dimensional plane passing through it determines a polytope $P_q$ with normal fan $\Sigma_q$ that contains $\gamma$. Hence, for each affine chart $V_{\gamma}$, the composition of the normalization map and the dominant morphism to the GIT quotient $\mathbb{C}P^n/\!\!/_{L_{-q}}(\mathbb{C}^*)^{n-2}$ induces an isomorphism
$$
V^{\nu}_{\gamma} \longrightarrow V_{\gamma} \longrightarrow V^q_{\gamma}.
$$
From the normality of $V^{\nu}_{\gamma}$ and $V^{q}_{\gamma}$ it follows that $V_{\gamma}$ is normal. From the normality on each chart $V_{\gamma}$ it follows that the Chow quotient $\mathbb{C}P^n/\!\!/_{Ch}(\mathbb{C}^*)^{n-2}$ is normal.
\end{proof}

Consider the induced effective action of the compact torus $T^{n-2}$ on $\mathbb{C}P^n$. Viewing $\mathbb{C}P^n$ in the standard way as a toric variety, by Theorem \ref{ourbigtheorem} and its corollaries in the toric case, we can apply the Buchstaber--Terzi\'c model for the orbit space $\mathbb{C}P^n/T^{n-2}$ with the following structural data:
\begin{itemize}
\item the moment map
$$\mu \colon \mathbb{C}P^{n} \to \mathbb{R}^{n-2},\quad [z_0:\cdots:z_n]\mapsto \sum^{n}_{i=0}\alpha_i \frac{|z_i|^2}{\sum^{n}_{j=0}|z_j|^2},$$
whose image is the convex $(n-2)$-dimensional polytope $Q=\operatorname{im}\mu$;
\item the stratification
$$W_\sigma = \{ [z_0:\cdots:z_n]\mid z_i \ne 0 \Leftrightarrow i\in \sigma\}\cong (\mathbb{C}^*)^{|\sigma|-1}\quad \text{for any}\quad\sigma \subseteq \{0,\ldots,n\},$$
consisting of algebraic tori isomorphic to $(\mathbb{C}^*)^{|\sigma|-1}$;
\item the polytopes
$$P_\sigma = \operatorname{conv}\{ \alpha_i \mid i\in \sigma\};$$
\item the spaces of parameters
$$F_\sigma = W_\sigma/(\mathbb{C}^*)^{n-2} \cong (\mathbb{C}^*)^{|\sigma|-1}/(\mathbb{C}^*)^{n-2} \cong (\mathbb{C}^*)^{|\sigma|-1-\dim P_\sigma};$$
\item the canonical homeomorphisms $$h_\sigma \colon W_\sigma/T^{n-2} \xrightarrow{\sim} \mathring P_\sigma \times F_\sigma,\quad h_\sigma = (\widehat{\mu},p_\sigma),$$ where $p_\sigma \colon W_\sigma/T^{n-2} \to F_\sigma$ is the quotient map;
\item the universal space of parameters
$$\mathcal{F} = \mathbb{C}P^n/\!\!/_{Ch}(\mathbb{C}^*)^{n-2},$$
which is a normal projective toric variety under the action of the residual torus $$\mathbb{C}^*_H\cong (\mathbb{C}^*)^{n}/(\mathbb{C}^*)^{n-2}\cong (\mathbb{C}^*)^2.$$ The fan of this toric variety is the secondary fan $S_{\operatorname{fan}}(A)$ in $M_{\mathbb{R}}/L_{\mathbb{R}}$, which is the normal fan of the secondary polytope $S_{\operatorname{poly}}(A)$ in $N_{\mathbb{R}}/L^*_{\mathbb{R}}$, where $M,N$ are, respectively, the lattices of one-parameter subgroups and characters of the torus $(\mathbb{C}^*)^n$, and $L$ is the lattice of the subtorus $H\subseteq (\mathbb{C}^*)^n$.
\item the virtual spaces of parameters 
$$\widetilde F_\sigma = \{ Z\in \mathcal{F}\mid \operatorname{supp}Z\cap W_\sigma \ne \varnothing\} \cong F_\sigma \times Y_\sigma$$
together with the structural projections $q_\sigma \colon \widetilde F_\sigma \to F_\sigma$.
\end{itemize}

Before proceeding to the description of the homotopy type of $\mathbb{C}P^n/T^{n-2}$ in the general case, we consider the following example, which illustrates our approach.

\begin{example}
Consider the effective action of the algebraic torus $(\mathbb{C}^*)^2$ on $\mathbb{C}P^4$ given by the formula
$$(s,t)\cdot [z_0:z_1:z_2:z_3:z_4]=[z_0:sz_1:s^2tz_2:st^{2}z_3:tz_4].$$
The moment polytope $Q$ for this action is $\operatorname{conv}A$, where $A$ is the corresponding configuration of weights.

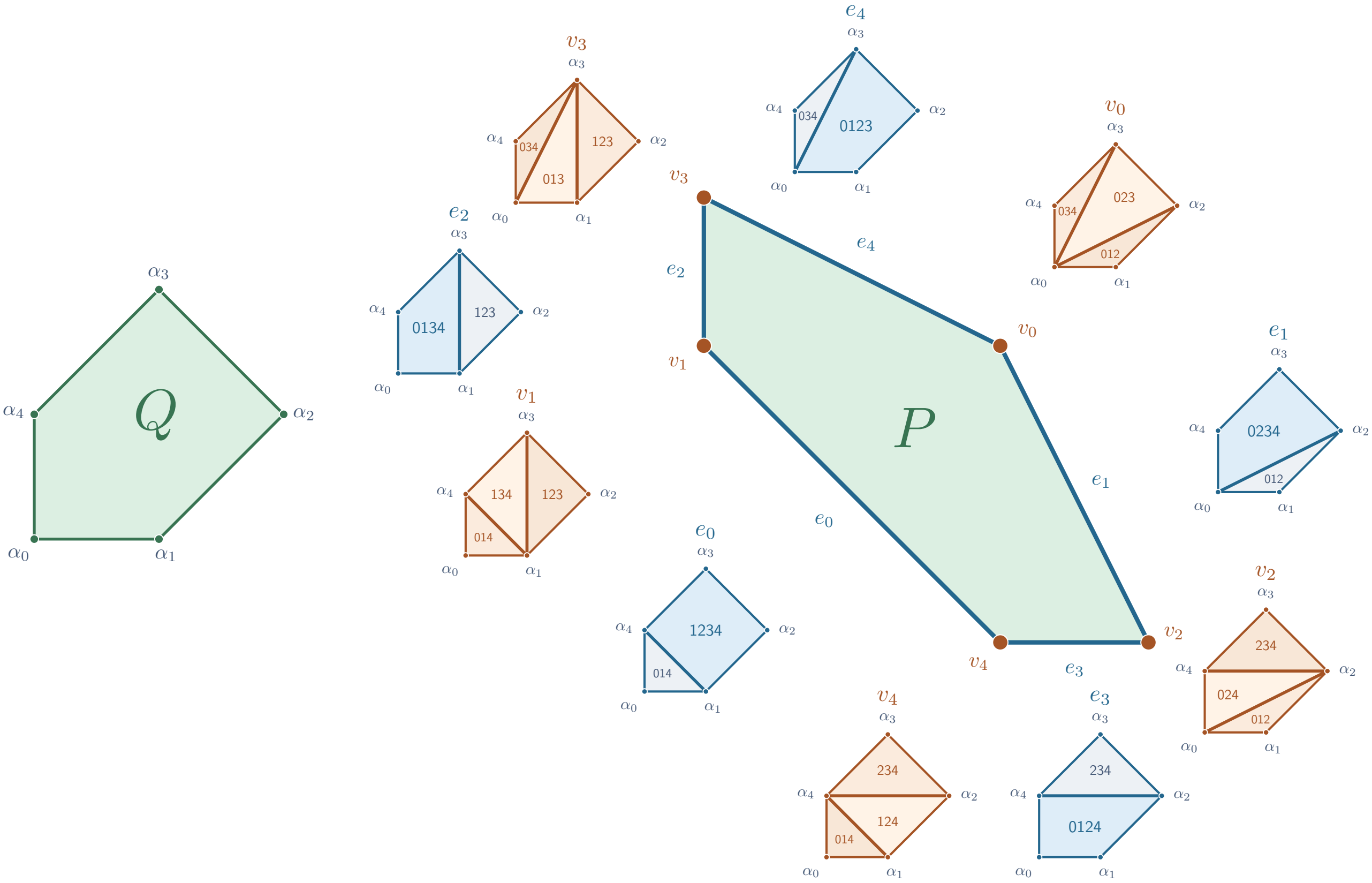
\begin{figure}[htbp]
  \centering
  \begingroup
\definecolor{CWink}{HTML}{142540}
\definecolor{CWmuted}{HTML}{435775}
\definecolor{CWface}{HTML}{387452}
\definecolor{CWfacefill}{HTML}{DCEFE2}
\definecolor{CWedge}{HTML}{24678E}
\definecolor{CWedgefill}{HTML}{DEEDF8}
\definecolor{CWvertex}{HTML}{A55425}
\definecolor{CWwarmA}{HTML}{F8E7D7}
\definecolor{CWwarmB}{HTML}{FFF3E7}
\definecolor{CWwarmC}{HTML}{FBEBDD}
\definecolor{CWcap}{HTML}{EDF1F5}

\sffamily
\par\noindent\resizebox{\linewidth}{!}{%
\begin{tikzpicture}[
  x=0.01cm,y=-0.01cm,line cap=round,line join=round,
  every node/.style={inner sep=0pt,outer sep=0pt,text=CWink}
]

\newcommand{\ChowSized}[2]{%
  \pgfmathsetmacro{\ChowScale}{#1/10}%
  \scalebox{\ChowScale}{\fontsize{10pt}{12pt}\selectfont #2}%
}

\newcommand{\ChowQ}[1]{%
  \coordinate (q0) at (-#1,#1);
  \coordinate (q1) at (0,#1);
  \coordinate (q2) at (#1,0);
  \coordinate (q3) at (0,-#1);
  \coordinate (q4) at (-#1,0);
}
\newcommand{\ChowMarks}[3]{%
  \foreach \idx/\dx/\dy in {0/-15/15,1/7/16,2/20/0,3/0/-16,4/-20/-2}{%
    \filldraw[fill=#1,draw=white,line width=.28pt]
      (q\idx) circle[radius=#2];
    \node[text=CWmuted] at ([shift={(\dx,\dy)}]q\idx)
      {\ChowSized{#3}{$\alpha_{\idx}$}};
  }%
}

\newcommand{\ChowCell}[6]{%
  \fill[#1] #2 -- cycle;
  \node[text=#5] at #3 {\ChowSized{#6}{#4}};
}

\newcommand{\ChowTile}[4]{%
  \begin{scope}[shift={#1}]
    \ChowQ{60}
    #4%
    \draw[#3,line width=.61pt] (q0)--(q1)--(q2)--(q3)--(q4)--cycle;
    \ChowMarks{#3}{.77pt}{4.41}
    \node[text=#3] at (0,-96) {\ChowSized{6.54}{$#2$}};
  \end{scope}%
}

\begin{scope}[shift={(292,537)}]
  \ChowQ{122}
  \filldraw[fill=CWfacefill,draw=CWface,line width=.79pt]
    (q0)--(q1)--(q2)--(q3)--(q4)--cycle;
  \ChowMarks{CWface}{1.20pt}{5.69}
  \node[text=CWface] at (-3,1) {\ChowSized{15.93}{$Q$}};
\end{scope}

\foreach \idx/\px/\py in {0/1115/470,1/825/470,2/1260/760,3/825/325,4/1115/760}
  \coordinate (p\idx) at (\px,\py);
\filldraw[fill=CWfacefill,draw=CWedge,line width=1.22pt]
  (p4)--(p2)--(p0)--(p3)--(p1)--cycle;
\foreach \idx/\px/\py in {0/1142/455,1/800/487,2/1285/751,3/801/305,4/1094/781}{%
  \filldraw[fill=CWvertex,draw=white,line width=.30pt]
    (p\idx) circle[radius=2.13pt];
  \node[text=CWvertex] at (\px,\py) {\ChowSized{5.97}{$v_{\idx}$}};
}
\foreach \idx/\px/\py in {0/943/641,1/1214/603,2/798/397,3/1188/787,4/984/371}
  \node[text=CWedge] at (\px,\py) {\ChowSized{5.97}{$e_{\idx}$}};
\node[text=CWface] at (1031,550) {\ChowSized{15.93}{$P$}};

\ChowTile{(1228,333)}{v_0}{CWvertex}{%
  \ChowCell{CWwarmA}{(q0)--(q1)--(q2)}{(-5.3,47.1)}{012}{CWvertex}{3.50}
  \ChowCell{CWwarmB}{(q0)--(q2)--(q3)}{(8.4,-8.4)}{023}{CWvertex}{3.98}
  \ChowCell{CWwarmC}{(q0)--(q3)--(q4)}{(-47.1,5.3)}{034}{CWvertex}{3.50}
  \draw[CWvertex,line width=.85pt] (q0)--(q2) (q0)--(q3);
}
\ChowTile{(652,615)}{v_1}{CWvertex}{%
  \ChowCell{CWwarmA}{(q1)--(q2)--(q3)}{(24.9,0)}{123}{CWvertex}{3.98}
  \ChowCell{CWwarmB}{(q1)--(q3)--(q4)}{(-24.9,0)}{134}{CWvertex}{3.98}
  \ChowCell{CWwarmC}{(q1)--(q4)--(q0)}{(-42.4,42.4)}{014}{CWvertex}{3.50}
  \draw[CWvertex,line width=.85pt] (q1)--(q3) (q1)--(q4);
}
\ChowTile{(1375,788)}{v_2}{CWvertex}{%
  \ChowCell{CWwarmA}{(q2)--(q3)--(q4)}{(0,-24.9)}{234}{CWvertex}{3.98}
  \ChowCell{CWwarmB}{(q2)--(q4)--(q0)}{(-37.1,22.9)}{024}{CWvertex}{3.98}
  \ChowCell{CWwarmC}{(q2)--(q0)--(q1)}{(-5.3,47.1)}{012}{CWvertex}{3.50}
  \draw[CWvertex,line width=.85pt] (q2)--(q4) (q2)--(q0);
}
\ChowTile{(701,270)}{v_3}{CWvertex}{%
  \ChowCell{CWwarmA}{(q3)--(q4)--(q0)}{(-47.1,5.3)}{034}{CWvertex}{3.50}
  \ChowCell{CWwarmB}{(q3)--(q0)--(q1)}{(-22.9,37.1)}{013}{CWvertex}{3.98}
  \ChowCell{CWwarmC}{(q3)--(q1)--(q2)}{(24.9,0)}{123}{CWvertex}{3.98}
  \draw[CWvertex,line width=.85pt] (q3)--(q0) (q3)--(q1);
}
\ChowTile{(1005,910)}{v_4}{CWvertex}{%
  \ChowCell{CWwarmA}{(q4)--(q0)--(q1)}{(-42.4,42.4)}{014}{CWvertex}{3.50}
  \ChowCell{CWwarmB}{(q4)--(q1)--(q2)}{(0,24.9)}{124}{CWvertex}{3.98}
  \ChowCell{CWwarmC}{(q4)--(q2)--(q3)}{(0,-24.9)}{234}{CWvertex}{3.98}
  \draw[CWvertex,line width=.85pt] (q4)--(q1) (q4)--(q2);
}

\ChowTile{(827,748)}{e_0}{CWedge}{%
  \ChowCell{CWcap}{(q4)--(q0)--(q1)}{(-42.4,42.4)}{014}{CWmuted}{3.50}
  \ChowCell{CWedgefill}{(q1)--(q2)--(q3)--(q4)}{(0,0)}{1234}{CWedge}{4.60}
  \draw[CWedge,line width=.85pt] (q4)--(q1);
}
\ChowTile{(1388,553)}{e_1}{CWedge}{%
  \ChowCell{CWcap}{(q0)--(q1)--(q2)}{(-5.3,47.1)}{012}{CWmuted}{3.50}
  \ChowCell{CWedgefill}{(q0)--(q2)--(q3)--(q4)}{(-15,0)}{0234}{CWedge}{4.60}
  \draw[CWedge,line width=.85pt] (q0)--(q2);
}
\ChowTile{(586,437)}{e_2}{CWedge}{%
  \ChowCell{CWcap}{(q1)--(q2)--(q3)}{(24.9,0)}{123}{CWmuted}{3.98}
  \ChowCell{CWedgefill}{(q0)--(q1)--(q3)--(q4)}{(-30,15)}{0134}{CWedge}{4.60}
  \draw[CWedge,line width=.85pt] (q1)--(q3);
}
\ChowTile{(1213,910)}{e_3}{CWedge}{%
  \ChowCell{CWcap}{(q2)--(q3)--(q4)}{(0,-24.9)}{234}{CWmuted}{3.98}
  \ChowCell{CWedgefill}{(q0)--(q1)--(q2)--(q4)}{(-15,30)}{0124}{CWedge}{4.60}
  \draw[CWedge,line width=.85pt] (q2)--(q4);
}
\ChowTile{(974,240)}{e_4}{CWedge}{%
  \ChowCell{CWcap}{(q3)--(q4)--(q0)}{(-47.1,5.3)}{034}{CWmuted}{3.50}
  \ChowCell{CWedgefill}{(q0)--(q1)--(q2)--(q3)}{(0,15)}{0123}{CWedge}{4.60}
  \draw[CWedge,line width=.85pt] (q3)--(q0);
}

\end{tikzpicture}%
}%
\par
\endgroup
  \caption{The secondary polytope $P=S_{\operatorname{poly}}(A)$, and the corresponding coherent polytopal subdivisions.}
  \label{fig:1}
\end{figure}

There are $2^5-1 = 31$ strata $W_\sigma$. The admissible polytopes $P_\sigma$ can be vertices, arbitrary segments (not necessarily boundary ones), triangles, quadrilaterals, and the whole of $Q$. From the explicit formula for the $(\mathbb{C}^*)^2$-action on $\mathbb{C}P^4$, we obtain
\begin{itemize}
    \item $F_\sigma = (\mathbb{C}^*)^2$ for $Q$,
    \item $F_\sigma = \mathbb{C}^*$ for any quadrilateral,
    \item $F_\sigma = \operatorname{pt}$ otherwise.
\end{itemize}

Consider all $\mathbb{C}^*_H$-orbits of the Chow quotient $\mathcal{F} =  \mathbb{C}P^4/\!\!/_{Ch}(\mathbb{C}^*)^{2}$, which is a normal toric variety over the secondary polytope $P$. By Theorem \ref{GKZcoherent}, each face of $P$ is in one-to-one correspondence with a coherent polytopal subdivision of $Q$. Moreover, the vertices $v_i$ of $P$ correspond to coherent triangulations, while $P$ itself corresponds to $Q$. Let us arrange these orbits in increasing order of dimension:
$$\text{zero-dimensional}\;\; V_0,V_1, V_2,V_3,V_4 \;\; \text{corresponding to the vertices}\;\; v_0,v_1,v_2,v_3,v_4,$$
$$\text{one-dimensional}\;\; E_0,E_1, E_2,E_3,E_4 \;\; \text{corresponding to the edges}\;\; e_0,e_1,e_2,e_3,e_4,$$
$$\text{two-dimensional}\;\; C \;\; \text{corresponding to the whole polytope}\;\; P.$$



To describe the homotopy type of $Y=\mathbb{C}P^4/T^2$, we start with the space $H(Q\times V_0) \subseteq Y$. First, we successively attach to it the subspaces $H(Q\times V_i)$ for $i=1,2,3,4$ up to homotopy, obtaining the space $Y_0$. Then, to the resulting space up to homotopy we attach $H(Q\times E_i)$ for $i=0,1,2,3,4$, obtaining $Y_1$. Finally, up to homotopy we attach $H(Q\times C)$ to $Y_1$, obtaining $Y_2\simeq Y$.

\emph{First step.} Take the subspace $H(Q\times V_0)$ in $Y$. Since $V_0$ is a $\mathbb{C}^*_H$-fixed point, we have a homeomorphism
$$j_0\colon Q \hookrightarrow Q\times V_0 \xrightarrow{H} H(Q\times V_0),$$
since $\widehat \mu \circ j_0 = \operatorname{id}_Q$. Next, we take another copy $H(Q\times V_1)\cong Q$ via the homeomorphism $j_1\colon Q \xrightarrow{\sim} H(Q\times V_1)$. We need to attach the second copy to the first along the set of their common $T^2$-orbits. Recall that for $q\in Q$ and $Z\in \mathcal{F}$, the $T^2$-orbit $H(q,Z)$ is defined as the intersection of $\mu^{-1}(q)$ with the unique polystable $(\mathbb{C}^*)^2$-orbit contained in $\operatorname{supp}Z$. Since all the polygons of the polytopal decomposition of $Q$ coming from the cycles of $V_0$ and $V_1$ correspond to the strata $W_\sigma$ with $F_\sigma = \operatorname{pt}$, the $T^2$-orbits $H(q,V_0)$ and $H(q,V_1)$ coincide if and only if $q$ lies in the common part of their polytopal decomposition, in this case $q\in \partial Q$, see Fig.~\ref{fig:1}. Thus, we have to glue two copies of $Q$ along $\partial Q$, and we obtain $S^2$.

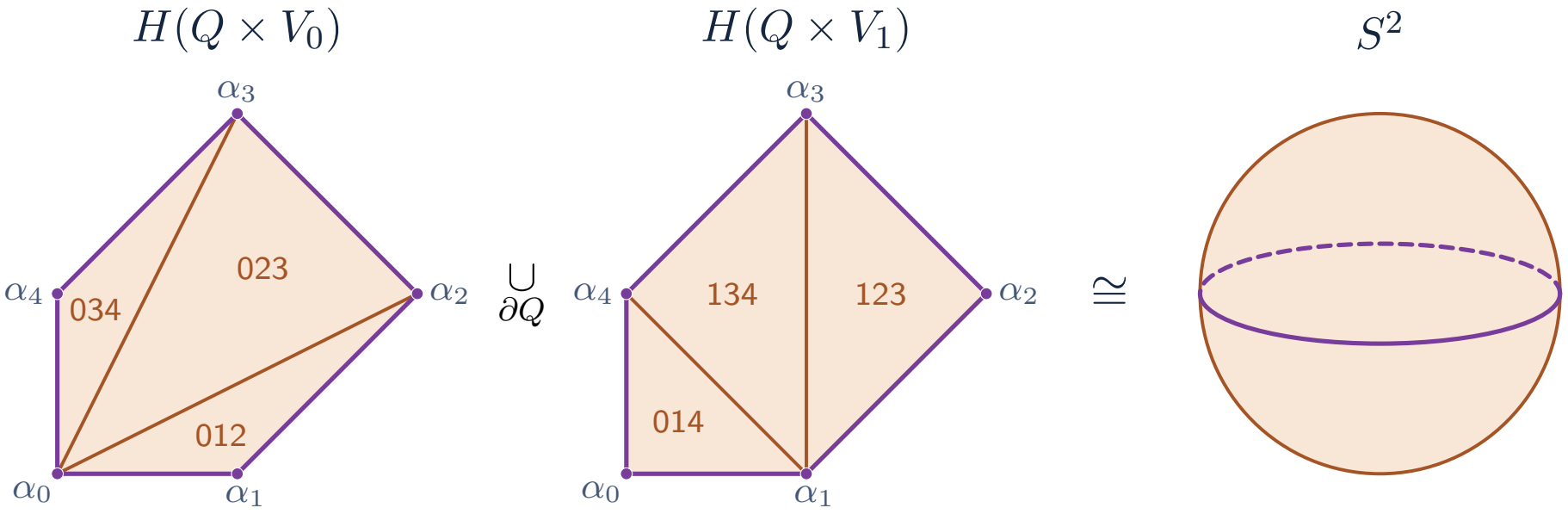
\begin{figure}[htbp]
  \centering
  \noindent\makebox[\linewidth][c]{%
  \resizebox{0.70904\linewidth}{!}{%
\begin{tikzpicture}[
  line cap=round,line join=round,
  every node/.style={inner sep=0pt,outer sep=0pt,text=CWink},
  chow seam/.style={draw=CWglue,line width=1.08pt},
  chow diagonal/.style={draw=CWvertex,line width=.82pt},
  chow weight/.style={text=CWmuted,font=\small},
  chow cell/.style={text=CWvertex,font=\sffamily\footnotesize},
  chow heading/.style={font=\large}
]
\definecolor{CWink}{HTML}{142540}
\definecolor{CWmuted}{HTML}{435775}
\definecolor{CWvertex}{HTML}{A55425}
\definecolor{CWwarm}{HTML}{F8E7D7}
\definecolor{CWglue}{HTML}{783C9A}

\newcommand{\ChowGluePentagon}[3]{%
  \begin{scope}[shift={(#1,0)}]
    \coordinate (q0) at (-1.55,-1.55);
    \coordinate (q1) at (0,-1.55);
    \coordinate (q2) at (1.55,0);
    \coordinate (q3) at (0,1.55);
    \coordinate (q4) at (-1.55,0);
    \fill[CWwarm] (q0)--(q1)--(q2)--(q3)--(q4)--cycle;
    #3%
    \draw[chow seam] (q0)--(q1)--(q2)--(q3)--(q4)--cycle;
    \foreach \i in {0,...,4}
      \filldraw[fill=CWglue,draw=white,line width=.23pt]
        (q\i) circle[radius=1.45pt];

    \node[chow weight,anchor=north east,xshift=-1pt,yshift=-2pt]
      at (q0) {$\alpha_0$};
    \node[chow weight,anchor=north,xshift=2pt,yshift=-3pt]
      at (q1) {$\alpha_1$};
    \node[chow weight,anchor=west,xshift=3pt]
      at (q2) {$\alpha_2$};
    \node[chow weight,anchor=south,yshift=3pt]
      at (q3) {$\alpha_3$};
    \node[chow weight,anchor=east,xshift=-3pt]
      at (q4) {$\alpha_4$};

    \node[chow heading] at (0,2.27) {$H(Q\times V_{#2})$};
  \end{scope}%
}

\ChowGluePentagon{0}{0}{%
  \draw[chow diagonal] (q0)--(q2) (q0)--(q3);
  \node[chow cell] at (-.14,-1.22) {012};
  \node[chow cell] at (.22,.22) {023};
  \node[chow cell] at (-1.22,-.14) {034};
}
\node[font=\large,text=black] at (2.45,-.04)
  {$\mathop{\cup}\limits_{\partial Q}$};
\ChowGluePentagon{4.9}{1}{%
  \draw[chow diagonal] (q1)--(q3) (q1)--(q4);
  \node[chow cell] at (.64,0) {123};
  \node[chow cell] at (-.64,0) {134};
  \node[chow cell] at (-1.10,-1.10) {014};
}

\node[font=\Large] at (7.51,0) {$\cong$};
\begin{scope}[shift={(9.84,0)}]
  \filldraw[fill=CWwarm,draw=CWvertex,line width=.82pt]
    (0,0) circle[radius=1.55cm];
  \draw[chow seam,densely dashed]
    (1.55,0) arc[start angle=0,end angle=180,x radius=1.55cm,y radius=.43cm];
  \draw[chow seam]
    (-1.55,0) arc[start angle=180,end angle=360,x radius=1.55cm,y radius=.43cm];
  \node[chow heading] at (0,2.27) {$S^2$};
\end{scope}
\end{tikzpicture}%
}%
}%
  \caption{The spaces $H(Q\times V_0)$ and $H(Q\times V_1)$ are glued along their common orbits.}
  \label{fig:2}
\end{figure}

\emph{Second step.} Now we will attach the space $H(Q\times V_2)$ to $S^2$ along their common part. Since $F_{012} = \operatorname{pt}$ and $Q_{012}\cup \partial Q$ is the common part of $S^2$ and $H(Q\times V_2)$, we obtain a sphere $S^2$ with a filled-in equator, which is homotopy equivalent to $S^2\vee S^2$, see Fig. \ref{fig:3}.

\begin{figure}[htbp]
  \centering

\noindent\resizebox{\linewidth}{!}{%
\begin{tikzpicture}[
  line cap=round,line join=round,
  every node/.style={inner sep=0pt,outer sep=0pt,text=CWink},
  chow seam/.style={draw=CWglue,line width=1.08pt},
  chow diagonal/.style={draw=CWvertex,line width=.82pt},
  chow sphere/.style={fill=CWwarm,draw=CWvertex,line width=.82pt},
  chow hatch/.style={pattern=north east lines,pattern color=CWglue},
  chow weight/.style={text=CWmuted,font=\small},
  chow cell/.style={text=CWvertex,font=\sffamily\footnotesize},
  chow shared cell/.style={chow cell,fill=CWwarm,inner sep=1.2pt},
  chow heading/.style={font=\large}
]
\definecolor{CWink}{HTML}{142540}
\definecolor{CWmuted}{HTML}{435775}
\definecolor{CWvertex}{HTML}{A55425}
\definecolor{CWwarm}{HTML}{F8E7D7}
\definecolor{CWglue}{HTML}{783C9A}

\begin{scope}
  \filldraw[chow sphere] (0,0) circle[radius=1.47cm];
  \coordinate (s0) at ({1.47*cos(212)},{.42*sin(212)});
  \coordinate (s1) at (0,-.42);
  \coordinate (s2) at ({1.47*cos(328)},{.42*sin(328)});
  \fill[chow hatch]
    (s0) arc[start angle=212,end angle=328,x radius=1.47cm,y radius=.42cm]
    .. controls (.70,.30) and (-.70,.30) .. (s0) -- cycle;
  \draw[chow seam,densely dashed]
    (1.47,0) arc[start angle=0,end angle=180,x radius=1.47cm,y radius=.42cm];
  \draw[chow seam]
    (-1.47,0) arc[start angle=180,end angle=360,x radius=1.47cm,y radius=.42cm];
  \draw[chow seam] (s2) .. controls (.70,.30) and (-.70,.30) .. (s0);
  \foreach \i in {0,...,2}
    \filldraw[fill=CWglue,draw=white,line width=.23pt]
      (s\i) circle[radius=1.45pt];
  \node[chow weight] at (-1.09,-.47) {$\alpha_0$};
  \node[chow weight] at (0,-.66) {$\alpha_1$};
  \node[chow weight] at (1.09,-.47) {$\alpha_2$};
  \node[chow shared cell] at (0,-.15) {012};
  \node[chow heading] at (0,2.27) {$S^2$};
\end{scope}

\node[font=\large,text=black] at (2.43,-.04)
  {$\mathop{\cup}\limits_{\partial Q\,\cup\,Q_{012}}$};

\begin{scope}[shift={(5.25,0)}]
  \coordinate (q0) at (-1.55,-1.55);
  \coordinate (q1) at (0,-1.55);
  \coordinate (q2) at (1.55,0);
  \coordinate (q3) at (0,1.55);
  \coordinate (q4) at (-1.55,0);
  \fill[CWwarm] (q0)--(q1)--(q2)--(q3)--(q4)--cycle;
  \fill[chow hatch] (q0)--(q1)--(q2)--cycle;
  \draw[chow diagonal] (q2)--(q4);
  \draw[chow seam] (q0)--(q2);
  \draw[chow seam] (q0)--(q1)--(q2)--(q3)--(q4)--cycle;
  \foreach \i in {0,...,4}
    \filldraw[fill=CWglue,draw=white,line width=.23pt]
      (q\i) circle[radius=1.45pt];
  \node[chow weight,anchor=north east,xshift=-1pt,yshift=-2pt]
    at (q0) {$\alpha_0$};
  \node[chow weight,anchor=north,xshift=2pt,yshift=-3pt]
    at (q1) {$\alpha_1$};
  \node[chow weight,anchor=west,xshift=3pt]
    at (q2) {$\alpha_2$};
  \node[chow weight,anchor=south,yshift=3pt]
    at (q3) {$\alpha_3$};
  \node[chow weight,anchor=east,xshift=-3pt]
    at (q4) {$\alpha_4$};
  \node[chow cell] at (0,.64) {234};
  \node[chow cell] at (-.96,-.59) {024};
  \node[chow shared cell] at (-.14,-1.22) {012};
  \node[chow heading] at (0,2.27) {$H(Q\times V_2)$};
\end{scope}

\node[font=\Large] at (7.62,0) {$\cong$};

\begin{scope}[shift={(9.44,0)}]
  \filldraw[chow sphere] (0,0) circle[radius=1.47cm];
  \filldraw[fill=CWwarm!88!CWvertex,chow seam]
    (0,0) ellipse[x radius=1.47cm,y radius=.42cm];
  \node[font=\large,text=CWvertex] at (0,0) {$D$};
  \node[chow heading] at (0,2.27) {$S^2\cup_{\partial D}D$};
\end{scope}

\draw[->,black,line width=.72pt] (11.16,0)--(12.25,0);
\node[font=\footnotesize,text=black,anchor=south] at (11.705,.12) {$D\mapsto *$};

\begin{scope}[shift={(14.48,0)}]
  \foreach \x in {-.98,.98}{
    \begin{scope}[xshift=\x cm]
      \filldraw[chow sphere] (0,0) circle[radius=.98cm];
      \draw[CWvertex!65,thin,densely dashed]
        (.98,0) arc[start angle=0,end angle=180,x radius=.98cm,y radius=.25cm];
      \draw[CWvertex!65,thin]
        (-.98,0) arc[start angle=180,end angle=360,x radius=.98cm,y radius=.25cm];
    \end{scope}
  }
  \fill[CWglue] (0,0) circle[radius=1.65pt];
  \node[chow heading] at (0,2.27) {$S^2\vee S^2$};
\end{scope}
\end{tikzpicture}%
}%
  \caption{The spaces $Y_{0,1}$ and $H(Q\times V_2)$ are glued along their common orbits.}
  \label{fig:3}
\end{figure}
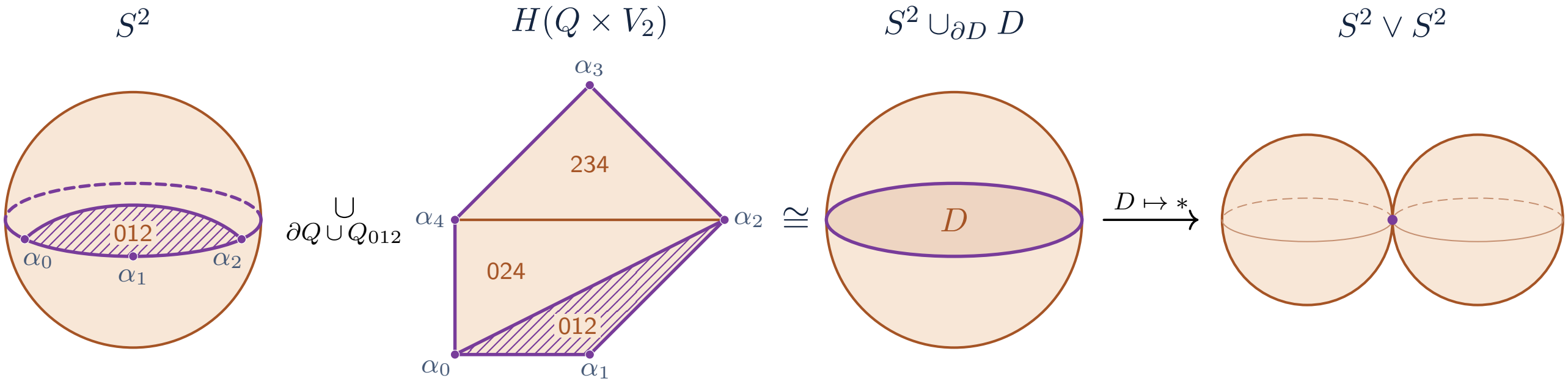

\emph{Third step} and \emph{Fourth step} are carried out analogously: the new copies of $Q$ are attached along their common parts to the basepoint of the wedge of spheres. We obtain $Y_0 \simeq \bigvee_{i = 1}^4 S^2$. We note that the space $Y_0$ can also be described up to homeomorphism. To do this, consider the simplex $\Delta^4 = [0,1,2,3,4]$ with vertices $0,1,2,3,4$. Then there is a homeomorphism
$$Y_0 \cong \operatorname{sk}_2 \Delta^4.$$
Indeed, each triangulation of the pentagon naturally embeds into $\Delta^4$.

\emph{Fifth step.} Now we attach $H(Q\times E_0)$ to $Y_0$. The closure of $H(Q\times E_0)$ is the space
$$H(Q\times V_1) \cup H(Q\times E_0) \cup H(Q\times V_4).$$
Its boundary part $H(Q\times V_1)\cup H(Q\times V_4)$ is glued into the sphere $S^2_{0}$, see Fig.~\ref{fig:4}.
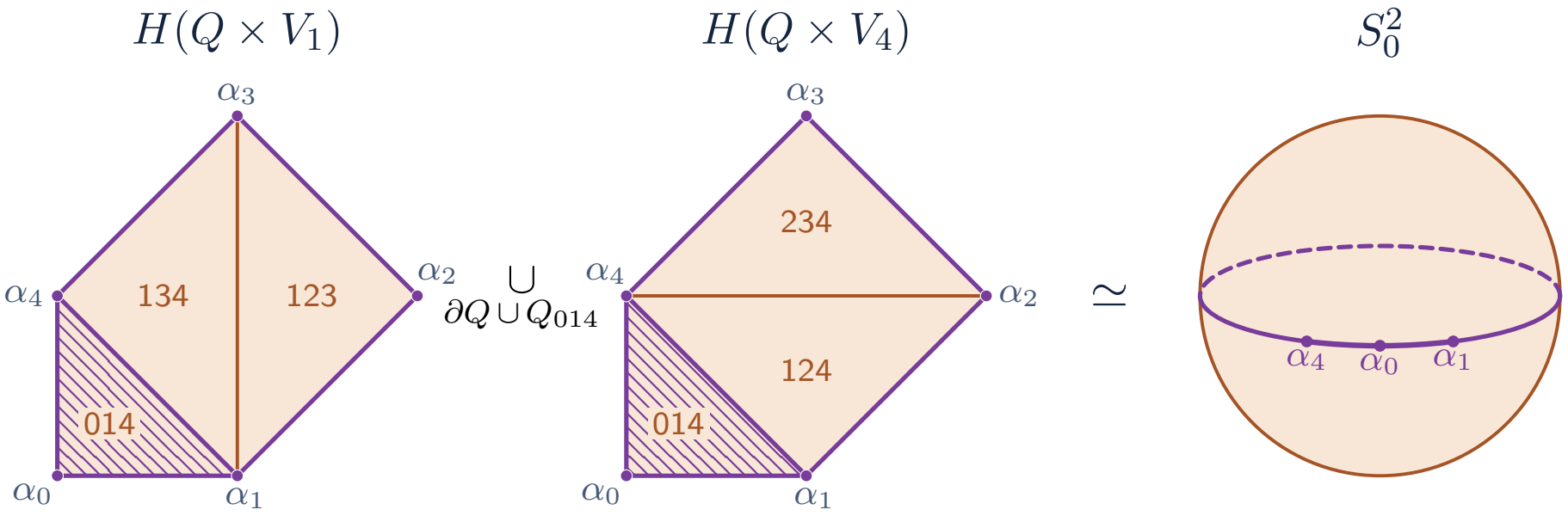
\begin{figure}[H]
  \centering

\noindent\makebox[\linewidth][c]{%
  \resizebox{0.70904\linewidth}{!}{%
\begin{tikzpicture}[
  line cap=round,line join=round,
  every node/.style={inner sep=0pt,outer sep=0pt,text=CWink},
  chow seam/.style={draw=CWglue,line width=1.08pt},
  chow cap hatch/.style={pattern=north west lines,pattern color=CWglue},
  chow outline/.style={draw=CWvertex,line width=.82pt},
  chow sphere/.style={fill=CWwarm,draw=CWvertex,line width=.82pt},
  chow weight/.style={text=CWmuted,font=\small},
  chow cell/.style={text=CWvertex,font=\sffamily\footnotesize},
  chow cap label/.style={chow cell,fill=CWwarm,inner sep=1.2pt},
  chow heading/.style={font=\large}
]
\definecolor{CWink}{HTML}{142540}
\definecolor{CWmuted}{HTML}{435775}
\definecolor{CWvertex}{HTML}{A55425}
\definecolor{CWwarm}{HTML}{F8E7D7}
\definecolor{CWedge}{HTML}{24678E}
\definecolor{CWedgefill}{HTML}{DEEDF8}
\definecolor{CWglue}{HTML}{783C9A}

\newcommand{\ChowWeightMarks}[2]{%
  \foreach \i in {0,...,4}
    \filldraw[fill=CWglue,draw=white,line width=.23pt]
      (q\i) circle[radius=1.45pt];
  \node[chow weight,anchor=north east,xshift=-1pt,yshift=-2pt]
    at (q0) {$\alpha_0$};
  \node[chow weight,anchor=north,xshift=2pt,yshift=-3pt]
    at (q1) {$\alpha_1$};
  \node[chow weight,#1] at (q2) {$\alpha_2$};
  \node[chow weight,anchor=south,yshift=3pt]
    at (q3) {$\alpha_3$};
  \node[chow weight,#2] at (q4) {$\alpha_4$};
}

\newcommand{\ChowEdgeEndpoint}[5]{%
  \begin{scope}[shift={(#1,0)}]
    \coordinate (q0) at (-1.55,-1.55);
    \coordinate (q1) at (0,-1.55);
    \coordinate (q2) at (1.55,0);
    \coordinate (q3) at (0,1.55);
    \coordinate (q4) at (-1.55,0);
    \fill[CWwarm] (q0)--(q1)--(q2)--(q3)--(q4)--cycle;
    \fill[chow cap hatch] (q0)--(q1)--(q4)--cycle;
    #3%
    \draw[chow seam] (q0)--(q1)--(q2)--(q3)--(q4)--cycle;
    \draw[chow seam] (q1)--(q4);
    \ChowWeightMarks{#4}{#5}
    \node[chow cap label] at (-1.10,-1.10) {014};
    \node[chow heading] at (0,2.27) {$H(Q\times V_{#2})$};
  \end{scope}%
}

\ChowEdgeEndpoint{0}{1}{%
  \draw[chow outline] (q1)--(q3);
  \node[chow cell] at (.64,0) {123};
  \node[chow cell] at (-.64,0) {134};
}{anchor=south,xshift=5pt,yshift=3pt}{anchor=east,xshift=-3pt}
\node[font=\large,text=black] at (2.45,-.04)
  {$\mathop{\cup}\limits_{\partial Q\,\cup\,Q_{014}}$};
\ChowEdgeEndpoint{4.9}{4}{%
  \draw[chow outline] (q2)--(q4);
  \node[chow cell] at (0,-.64) {124};
  \node[chow cell] at (0,.64) {234};
}{anchor=west,xshift=3pt}{anchor=south,xshift=-5pt,yshift=3pt}
\node[font=\Large] at (7.51,0) {$\simeq$};

\begin{scope}[shift={(9.84,0)}]
  \filldraw[chow sphere] (0,0) circle[radius=1.55cm];
  \draw[chow seam,densely dashed]
    (1.55,0) arc[start angle=0,end angle=180,x radius=1.55cm,y radius=.43cm];
  \draw[chow seam]
    (-1.55,0) arc[start angle=180,end angle=360,x radius=1.55cm,y radius=.43cm];
  \def\ChowArcStart{246}
  \def\ChowArcEnd{294}
  \draw[chow seam,line width=1.35pt]
    ({1.55*cos(\ChowArcStart)},{.43*sin(\ChowArcStart)})
    arc[start angle=\ChowArcStart,end angle=\ChowArcEnd,x radius=1.55cm,y radius=.43cm];
  \foreach \idx/\angle in {4/\ChowArcStart,0/270,1/\ChowArcEnd}{
    \coordinate (edge-mark) at ({1.55*cos(\angle)},{.43*sin(\angle)});
    \fill[CWglue] (edge-mark) circle[radius=1.45pt];
    \node[chow weight,text=CWglue,anchor=north,yshift=-2pt]
      at (edge-mark) {$\alpha_\idx$};
  }
  \node[chow heading] at (0,2.27) {$S^2_{0}$};
\end{scope}
\end{tikzpicture}%
}%
}%
  \caption{The boundary part of $H(Q\times E_0)$ is glued into the sphere $S^2_{0}$.}
  \label{fig:4}
\end{figure}
\noindent Consider $H(Q\times E_0)$. This is a family of copies of the polytope $Q$ parametrized by the torus $\mathbb{C}^*$, which are glued to each other along their common $T^2$-orbits that constitute the entire boundary part $\partial Q$ and the triangle $Q_{014}$. Moreover, the $T^2$-orbits constituting $\partial Q\cup Q_{014}$ coincide with the $T^2$-orbits constituting the same part for $H(Q\times V_1)$ and $H(Q\times V_4)$. Thus, there is a homotopy equivalence
$$H(Q\times \overline{E}_0) \simeq \partial Q_{1234} * \mathbb{C}P^1 \cong S^1 * S^2 \cong S^4.$$ 
We obtain a four-dimensional sphere containing the sphere $S^2_{0}$, along which it is attached to the space $Y_0$, see Fig.~\ref{fig:5}. Thus, the resulting space is homotopy equivalent to $S^4 \vee \bigvee^3 S^2$.

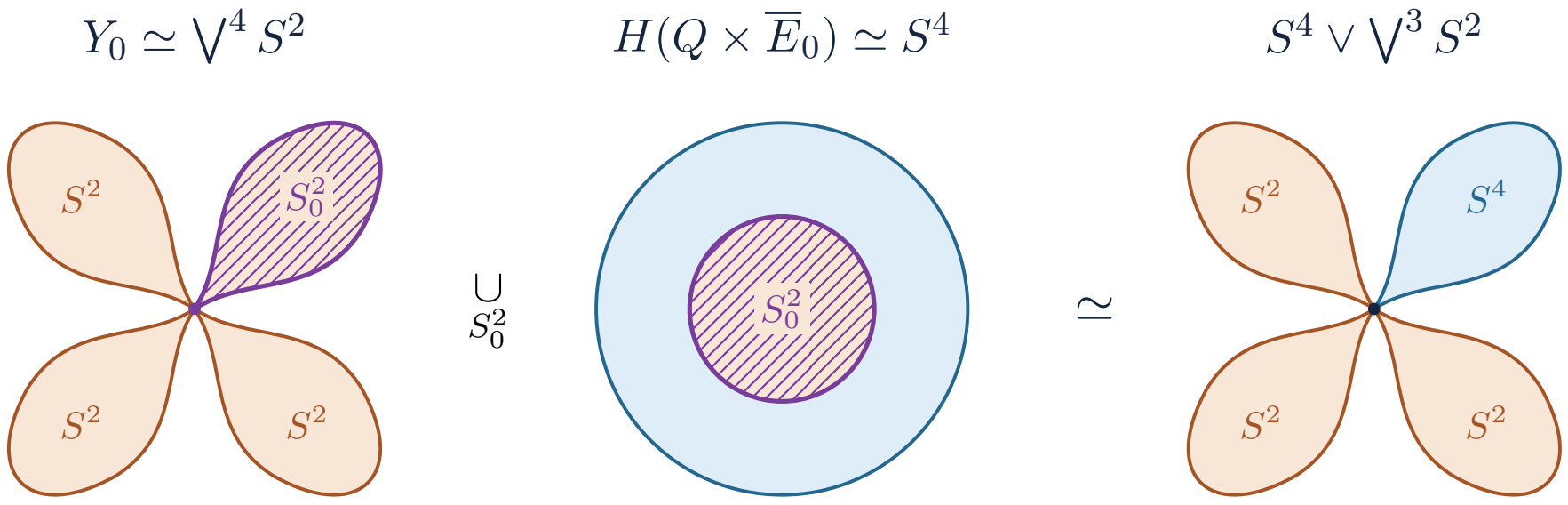
\begin{figure}[htbp]
  \centering

\noindent\makebox[\linewidth][c]{%
  \resizebox{0.70904\linewidth}{!}{%
    \makebox[381.81328pt][c]{%
\begin{tikzpicture}[
  line cap=round,line join=round,
  every node/.style={inner sep=0pt,outer sep=0pt,text=CWink},
  chow seam/.style={draw=CWglue,line width=1.08pt},
  chow hatch/.style={pattern=north east lines,pattern color=CWglue},
  chow sphere/.style={fill=CWwarm,draw=CWvertex,line width=.82pt},
  chow blue sphere/.style={fill=CWedgefill,draw=CWedge,line width=.82pt},
  chow lobe/.style={scale=1.01555},
  chow heading/.style={font=\large}
]
\definecolor{CWink}{HTML}{142540}
\definecolor{CWvertex}{HTML}{A55425}
\definecolor{CWwarm}{HTML}{F8E7D7}
\definecolor{CWedge}{HTML}{24678E}
\definecolor{CWedgefill}{HTML}{DEEDF8}
\definecolor{CWglue}{HTML}{783C9A}

\def\ChowSphereLobe{%
  (0,0) .. controls (.50,-.10) and (.78,-.66) .. (1.43,-.51)
  .. controls (2.21,-.29) and (2.21,.29) .. (1.43,.51)
  .. controls (.78,.66) and (.50,.10) .. (0,0) -- cycle%
}
\newcommand{\ChowOtherSpheres}{%
  \foreach \a in {135,225,315}{
    \begin{scope}[rotate=\a,chow lobe]
      \filldraw[chow sphere] \ChowSphereLobe;
      \node[font=\small,text=CWvertex] at (1.31,0) {$S^2$};
    \end{scope}
  }%
}

\begin{scope}
  \ChowOtherSpheres
  \begin{scope}[rotate=45,chow lobe]
    \fill[CWwarm] \ChowSphereLobe;
    \fill[chow hatch] \ChowSphereLobe;
    \draw[chow seam] \ChowSphereLobe;
    \node[font=\small,text=CWglue,fill=CWwarm,inner sep=1.1pt]
      at (1.30,0) {$S^2_{0}$};
  \end{scope}
  \fill[CWglue] (0,0) circle[radius=1.45pt];
  \node[chow heading] at (0,2.27)
    {$Y_0\simeq\bigvee\nolimits^{4} S^2$};
\end{scope}

\node[font=\large,text=black] at (2.45,-.04)
  {$\mathop{\cup}\limits_{S^2_{0}}$};

\begin{scope}[shift={(4.9,0)}]
  \filldraw[chow blue sphere] (0,0) circle[radius=1.55cm];
  \fill[CWwarm] (0,0) circle[radius=.77cm];
  \fill[chow hatch] (0,0) circle[radius=.77cm];
  \draw[chow seam] (0,0) circle[radius=.77cm];
  \node[font=\small,text=CWglue,fill=CWwarm,inner sep=1.4pt]
    at (0,0) {$S^2_{0}$};
  \node[chow heading] at (0,2.27)
    {$H(Q\times\overline{E}_0)\simeq S^4$};
\end{scope}

\node[font=\Large] at (7.51,0) {$\simeq$};

\begin{scope}[shift={(9.84,0)}]
  \ChowOtherSpheres
  \begin{scope}[rotate=45,chow lobe]
    \filldraw[chow blue sphere] \ChowSphereLobe;
    \node[font=\small,text=CWedge] at (1.31,0) {$S^4$};
  \end{scope}
  \fill[CWink] (0,0) circle[radius=1.45pt];
  \node[chow heading] at (0,2.27)
    {$S^4\vee\bigvee\nolimits^{3}S^2$};
\end{scope}
\end{tikzpicture}%
}%
}%
}%
  \caption{The space $H(Q\times \overline{E}_0)$ is attached to $Y_0$ along the sphere $S^2_{0}$.}
  \label{fig:5}
\end{figure}

The \emph{sixth step}, the \emph{seventh step}, and the \emph{eighth step} are analogous. We attach $H(Q \times E_{1})$, $H(Q \times E_{2})$, and $H(Q \times E_{3})$. We obtain $\bigvee_{i = 0}^3 S ^4$.

\emph{Ninth step.} The space $H(Q\times \overline{E}_4)$ is homotopy equivalent to $S^4$ but is attached to $\bigvee_{i = 0}^3 S^4$. Up to homotopy equivalence, for $E_i$ with $i=0,\ldots,4$ we attach a sphere $S^4$ to $Y_0$ along the sphere $S_i^2=\partial \Delta_i^3$ spanned by the four vertices different from $i$, that is $\Delta^3_i = \{x_i =0\}$. In particular, we fill in all the boundaries $\partial\Delta^3_i$. All tetrahedra $\Delta^3_i$ form together the non-contractible space $S^3=\partial \Delta^4$. Up to homotopy equivalence, we obtain
$$Y_1 \simeq S^3 \vee \bigvee^4_{i=0} S_i^4.$$

\emph{Tenth step.} It remains to attach the space $H(Q\times C)$ to $Y_1$. The boundary of $C$ in $\mathcal{F}$ is the union
$$D = \bigcup^4_{i=0} \overline{E}_i.$$
Over $\mathring Q \times C$, the projection $H$ defines a homeomorphism onto its image $W_{01234}/T^2 \cong \mathring Q \times F_{01234}$. Hence, we are interested in the behavior of the projection $H$ along
$$B=(\partial Q \times \mathcal{F})\cup (Q\times D).$$
Note that $H(Q\times D) = Y_1$ and $H(\partial Q \times \mathcal{F}) \subseteq Y_1$. Therefore, there is a homeomorphism
\begin{equation}\label{toppushout}
Y\cong Y_1 \cup_{H|_B} (Q\times \mathcal{F}).
\end{equation}
Consider again the copy $Q_0=H(Q\times V_0)$ of the moment polytope $Q$ in the space $Y$. Let
$$B_0 = (\partial Q\times \mathcal{F}) \cup (Q\times V_0) \subset B.$$
Then $H(B_0) = Q_0$. Indeed, for points $(q,Z)\in \partial Q \times \mathcal{F}$ we have $H(q,Z)=H(q,V_0)$. It follows that in formula (\ref{toppushout}) one can simultaneously contract the subspace $B_0$ in $Q\times \mathcal{F}$ and its image $Q_0$ in $Y_1$. We obtain a homeomorphism
$$Y/Q_0 \cong (Y_1/Q_0) \cup_{B/B_0} (Q\times \mathcal{F})/B_0.$$
Observe that
$$(Q\times \mathcal{F})/B_0 = \frac{Q\times \mathcal{F}}{(\partial Q\times \mathcal{F}) \cup (Q\times V_0)} \cong (Q/\partial Q) \wedge (\mathcal{F},V_0) \cong \Sigma^2 \mathcal{F}$$
and also
$$B/B_0 = \frac{(\partial Q \times \mathcal{F})\cup (Q\times D)}{(\partial Q\times \mathcal{F}) \cup (Q\times V_0)} = \frac{Q\times D}{(\partial Q\times D) \cup (Q\times V_0)} \cong (Q/\partial Q) \wedge (D,V_0) \cong \Sigma^2 D.$$
Putting everything together, we obtain the following consequence of formula (\ref{toppushout})
\begin{equation}\label{newtoppushout}
Y/Q_0 \cong (Y_1/Q_0) \cup_{h_D} \Sigma^2 \mathcal{F},\quad h_D \colon \Sigma^2D \to Y_1/Q_0. 
\end{equation}
Consider the quotient map
$$\pi \colon Q\times D \longrightarrow \Sigma^2D.$$
Denote by $R_i$ the unique triangle in the polyhedral subdivision corresponding to the edge $e_i$ of $P$. For example, for the edge $e_0$ we have $R_0 = Q_{014}$. Define the subcomplex
$$K:=\bigcup^{4}_{i=0} \pi(R_i \times \overline{E}_i) \subset \Sigma^2D.$$
This subcomplex is contractible, because each of the triangles $R_i$ can be contracted onto the boundary $\partial Q$, and $\pi(\partial Q \times \overline{E}_i) = \operatorname{pt}$. Note that
$$h_D(K)=L/Q_0,\quad \text{where}\quad L=Q_0 \cup \bigcup^{4}_{i=0}H(R_i \times \overline{E}_i) = Q_0 \cup Q_{014}\cup Q_{123}\cup Q_{234}.$$
Hence, $L/Q_0$ is contractible. Thus, we obtain the diagram
$$
\xymatrix@C=3em@R=2em{
  \Sigma^{2}D
    \ar[r]^{h_D}
    \ar[d]_{\simeq}
  & Y_1/Q_0
    \ar[d]^{\simeq}
  \\
  (\Sigma^{2}D)/K
    \ar[r]^{\cong}
  & Y_1/L\,.
}
$$
Thereby we have shown that $h_D$ is a homotopy equivalence. Finally, from the contractibility of $Q_0$ we obtain the homotopy equivalence
\begin{equation}
Y\simeq \Sigma^{2}\mathcal{F}.
\end{equation}

\end{example}

Let us return to the general case of a complexity two $T^{n-2}$ action on $\mathbb{C}P^n$. The description of the homotopy type of $\mathbb{C}P^{n}/T^{n-2}$ can be carried out analogously to the example above if the $(n-2)$-dimensional moment polytope $Q$ is simplicial, that is, each of its faces is a simplex. Indeed, in this case, $F_\sigma$ for each boundary simplex is a point. Therefore, the projection $H$ contracts $\mathcal{F}$ to a point along $\partial Q$. We start with the vertices $V_i$, where $i = 0, 1,\ldots, r - 1$, of the secondary polytope $P$; they correspond to triangulations of the moment polytope $Q$, which together form the space
\begin{equation}
Y_0 \simeq \bigvee_{i = 0}^{r - 2}S^{n - 2}.
\end{equation}
Next, we consider the edges $e_i$ of $P$ and obtain
\begin{equation}
Y_1 \simeq S^{n-1} \vee \bigvee_{i = 0}^{r - 1} S^{n}_i.
\end{equation}
Then we define the spaces $B,B_0$ in exactly the same way and obtain the homeomorphism (\ref{toppushout}). Now,
\begin{equation}
(Q\times \mathcal{F})/B_0 \cong S^{n-2} \wedge (\mathcal{F},V_0)\cong \Sigma^{n-2} \mathcal{F}.
\end{equation}
Finally, we obtain an analogue of formula (\ref{newtoppushout}):
\begin{equation}
Y/Q_0 \cong (Y_1/Q_0) \cup_{h_D} \Sigma^{n-2} \mathcal{F},\quad h_D \colon \Sigma^{n-2}D \to Y_1/Q_0. 
\end{equation}
Since $h_D$ is a homotopy equivalence and the polytope $Q_0$ is contractible, we obtain the following result.
\begin{theorem}
Let $A$ be a configuration of weights of an effective linear $T^{n-2}$-action on $\mathbb{C}P^n$ in general position, such that the moment polytope $Q$ is simplicial. Then the orbit space $\mathbb{C}P^n/T^{n-2}$ is homotopy equivalent to the suspension $\Sigma^{n-2}\mathcal{F} = \Sigma^{n-2}(X_{S_{\operatorname{poly}}(A)})$.
\end{theorem}



\subsection*{Acknowledgements}
The authors express their deep gratitude to Victor M.~Buchstaber and Taras E.~Panov for the creative atmosphere, support, and attentive guidance, and to Svjetlana Terzi\'c for kind and helpful discussions of the results of this paper. The authors are grateful to Alexander Yu.~Yuran, Mikhail N.~Shengelia, and Fedor E.~Vylegzhanin for useful discussions. The authors would also like to thank Alexey V.~Litvinov and Vassily G.~Gorbounov for help and support.\\\\
The study has been funded within the framework of the HSE University Basic Research Program (HSE-BR-2025-023).

\normalsize

\begin{thebibliography}{99}
\bibitem{Ayzenberg}
A.~Ayzenberg, \emph{Torus actions of complexity one and their local properties}, Proc. Steklov Inst. Math. \textbf{302} (2018), no.~2, 16--32.
\bibitem{Atiyah}
M.~F.~Atiyah, \emph{Convexity and commuting Hamiltonians}, Bull. London Math. Soc. \textbf{14} (1982), no.~1, 1--15.
\bibitem{BialynickiBirulaSommese}
A.~Bialynicki-Birula, A.~Sommese, \emph{Quotients by $\mathbb{C}^{*}\times\mathbb{C}^{*}$ actions}, Trans. Amer. Math. Soc. \textbf{289} (1985), no.~2, 519--543.
\bibitem{BilleraSturmfels}
L.~J.~Billera, B.~Sturmfels, \emph{Fiber polytopes}, Ann. of Math. (2) \textbf{135} (1992), no.~3, 527--549.
\bibitem{NEWBT}
V.~M.~Buchstaber, S.~Terzi\'c, \emph{Cohomology of symplectic $T^n$-reductions and compactifications of $\mathcal{M}_{0,n}$}, arXiv:2602.21751.
\bibitem{BT0}
V.~M.~Buchstaber, S.~Terzi\'c, \emph{Smooth manifolds in $G_{n,2}$ and $\mathbb{C}P^{N}$ defined by symplectic reductions of $T^n$-action}, arXiv:2507.04582.
\bibitem{BT1}
V.~M.~Buchstaber, S.~Terzi\'c, \emph{The foundations of $(2n,k)$-manifolds}, Mat. Sb. \textbf{210} (2019), no.~4, 41--86 (in Russian); Sb. Math. \textbf{210} (2019), no.~4, 508--549.
\bibitem{BT2}
V.~M.~Buchstaber, S.~Terzi\'c, \emph{Toric topology of the complex Grassmann manifolds}, Moscow Math. J. \textbf{19} (2019), no.~3, 397--463.
\bibitem{BT3}
V.~M.~Buchstaber, S.~Terzi\'c, \emph{Resolution of singularities of the orbit spaces $G_{n,2}/T^{n}$}, Trudy Mat. Inst. Steklova \textbf{317} (2022), 27--63 (in Russian); Proc. Steklov Inst. Math. \textbf{317} (2022), 21--54.
\bibitem{BT4}
V.~M.~Buchstaber, S.~Terzi\'c, \emph{Topology and geometry of the canonical action of $T^{4}$ on the complex Grassmannian $G_{4,2}$ and the complex projective space $\mathbb{C}P^{5}$}, Moscow Math. J. \textbf{16} (2016), no.~2, 237--273.
\bibitem{BT5}
V.~M.~Buchstaber, S.~Terzi\'c, \emph{The orbit spaces $G_{n,2}/T^{n}$ and the Chow quotients $G_{n,2}//(\mathbb{C}^{*})^{n}$ of the Grassmann manifolds $G_{n,2}$}, Mat. Sb. \textbf{214} (2023), no.~12, 46--75 (in Russian); Sb. Math. \textbf{214} (2023), no.~12, 1694--1720.
\bibitem{BT6}
V.~M.~Buchstaber, S.~Terzi\'c, \emph{Moduli spaces of weighted pointed stable curves and toric topology of Grassmann manifolds}, J. Geom. Phys. \textbf{215} (2025).
\bibitem{BP}
V.~M.~Buchstaber, T.~E.~Panov, \emph{Toric Topology}, Mathematical Surveys and Monographs \textbf{204}, American Mathematical Society, Providence, RI, 2015, 518~pp.
\bibitem{Chow}
W-L.~Chow, \emph{On the geometry of algebraic homogeneous spaces}, Ann. of Math. (2) \textbf{50} (1949), 32--67.
\bibitem{Cherepanov}
V.~V.~Cherepanov, \emph{Orbit spaces of torus actions on Hessenberg varieties}, Mat. Sb. \textbf{212} (2021), no.~12, 115--136 (in Russian).
\bibitem{DeConciniProcesi}
C.~De Concini, C.~Procesi, \emph{Wonderful models of subspace arrangements}, Selecta Math. (N.S.) \textbf{1} (1995), no.~3, 459--494.
\bibitem{DolgachevHu}
I.~V.~Dolgachev, Y.~Hu, \emph{Variation of geometric invariant theory quotients}, Publ. Math. Inst. Hautes \'Etudes Sci. \textbf{87} (1998), 5--51.
\bibitem{GelfandGoresky}
I.~M.~Gelfand, R.~M.~Goresky, R.~D.~MacPherson, V.~V.~Serganova, \emph{Combinatorial geometries, convex polyhedra, and Schubert cells}, Adv. Math. \textbf{63} (1987), 301--316.
\bibitem{GelfandKapranovZelevinsky}
I.~M.~Gelfand, M.~M.~Kapranov, A.~V.~Zelevinsky, \emph{Discriminants, resultants, and multidimensional determinants}, Birkh\"{a}user, Boston, MA, 2008. Reprint of the 1994 edition.
\bibitem{GelfandZelevinskyKapranovHyp}
I.~M.~Gelfand, A.~V.~Zelevinsky, M.~M.~Kapranov, \emph{Hypergeometric functions and toric varieties}, Funktsional. Anal. i Prilozhen. \textbf{23} (1989), no.~2, 12--26 (in Russian); English transl.: Funct. Anal. Appl. \textbf{23} (1989), no.~2, 94--106.
\bibitem{GelfandZelevinskyKapranovDokl}
I.~M.~Gelfand, A.~V.~Zelevinsky, M.~M.~Kapranov, \emph{Newton polyhedra of principal $A$-determinants}, Dokl. Akad. Nauk SSSR \textbf{308} (1989), no.~1, 20--23.
\bibitem{GelfandSerganova}
I.~M.~Gelfand, V.~V.~Serganova, \emph{Combinatorial geometry and torus strata on compact homogeneous spaces}, Russian Math. Surveys \textbf{42} (1987), no.~2, 107--134.
\bibitem{GoreskyMacPherson}
M.~Goresky, R.~MacPherson, \emph{On the topology of algebraic torus actions}, Algebraic Groups, Proc. Symp., Utrecht/Neth. 1986, Lecture Notes in Math. \textbf{1271}, Springer, Berlin, 1987, 73--90.
\bibitem{Guillemin}
V.~W.~Guillemin, S.~Sternberg, \emph{Convexity properties of the moment mapping}, Invent. Math. \textbf{67} (1982), 491--513.
\bibitem{Hassett}
B.~Hassett, \emph{Moduli spaces of weighted pointed stable curves}, Adv. Math. \textbf{173} (2003), no.~2, 316--352.
\bibitem{HuTopological}
Y.~Hu, \emph{Topological aspects of Chow quotients}, J. Differential Geom. \textbf{69} (2005), no.~3, 399--440.
\bibitem{HuThesis}
Y.~Hu, \emph{Geometry and topology of quotient varieties}, Thesis, MIT, 1991.
\bibitem{HuLiuYau}
Y.~Hu, C.-H.~Liu, S.-T.~Yau, \emph{Toric morphisms and fibrations of toric Calabi--Yau hypersurfaces}, Adv. Theor. Math. Phys. \textbf{6} (2002), no.~3, 457--506.
\bibitem{Ivanovic}
V.~Ivanovi\'c, S.~Terzi\'c, \emph{$\mathbb{Z}_{2}$-homology of the orbit spaces $G_{n,2}/T^{n}$}, Trudy Mat. Inst. Steklova \textbf{326} (2024).
\bibitem{KarshonTolman}
Y.~Karshon, S.~Tolman, \emph{Topology of complexity one quotients}, Pacific J. Math. \textbf{308} (2020), no.~2, 333–346.
\bibitem{Kapranov}
M.~M.~Kapranov, \emph{Chow quotients of Grassmannians I}, I.~M.~Gelfand Seminar, Adv. Soviet Math. \textbf{16}, Amer. Math. Soc., Providence, RI, 1993, 29--110.
\bibitem{KapranovSZ}
M.M. Kapranov, B. Sturmfels and A.V. Zelevinsky, \emph{Quotients of toric varieties}, Math. Ann. \textbf{290} (1991), 643-655.
\bibitem{Kazaryan}
M.~E.~Kazaryan, S.~K.~Lando, V.~V.~Prasolov, \emph{Algebraic curves: Towards Moduli Spaces}, Moscow Lectures, Springer, 2018.
\bibitem{KempfNess}
G.~Kempf, L.~Ness, \emph{The length of vectors in representation spaces}, Algebraic Geometry (Copenhagen, 1978), Lecture Notes in Math. \textbf{732}, Springer, Berlin, 1979, 233--243.
\bibitem{Klemyatin}
N.~Klemyatin, \emph{Universal spaces of parameters for complex Grassmann manifolds $G_{q+1,2}$}, arXiv:1905.03047v1, 2019.
\bibitem{Kirwan}
F.~C.~Kirwan, \emph{Cohomology of Quotients in Symplectic and Algebraic Geometry}, Mathematical Notes \textbf{31}, Princeton University Press, Princeton, NJ, 1984.
\bibitem{MumfordFogartyKirwan}
D.~Mumford, J.~Fogarty, F.~Kirwan, \emph{Geometric Invariant Theory}, 3rd ed., Ergebnisse der Mathematik und ihrer Grenzgebiete (3) \textbf{34}, Springer-Verlag, Berlin, 1994.
\bibitem{PanovExponential}
T.~E.~Panov, \emph{Exponential actions defined by vector configurations, Gale duality, and moment-angle manifolds}, Bull. Lond. Math. Soc. \textbf{57} (2025), no.~9, 2571--2629.
\bibitem{Suess}
H.~S\"u\ss, \emph{Toric topology of the Grassmannian of planes in $\mathbb{C}^5$ and the del Pezzo surface of degree 5}, Mosc. Math. J. \textbf{21} (2021), no.~3, 639--652.
\bibitem{SuessILP}
H.~S\"u\ss, \emph{Orbit Spaces of Maximal Torus Actions on Oriented Grassmannians of Planes}, Springer Proc. Math. Stat. \textbf{386}, Springer, Cham, 2022, pp.~335--349.
\bibitem{Ziegler}
G.~M.~Ziegler, \emph{Lectures on Polytopes}, Graduate Texts in Mathematics \textbf{152}, Springer-Verlag, New York, 1995.
\end{thebibliography}
\end{document}